\documentclass[11pt,a4paper]{article}
\usepackage[T1]{fontenc}
\usepackage[utf8]{inputenc}
\usepackage{lmodern}
\usepackage[margin=27mm,top=29mm,bottom=28mm,headheight=15pt,headsep=14pt]{geometry}
\usepackage{mathtools,amssymb,amsthm}
\usepackage[authoryear,round]{natbib}
\usepackage{microtype}
\usepackage{array,booktabs,enumitem,placeins,tikz}
\usepackage[font=small,labelfont=bf,labelsep=period]{caption}
\usepackage{fancyhdr}
\definecolor{linkink}{RGB}{24,72,108}
\definecolor{citeink}{RGB}{20,85,89}
\usepackage[unicode,colorlinks=true,linkcolor=linkink,citecolor=citeink,urlcolor=linkink]{hyperref}
\hypersetup{
  pdftitle={Sharp sparsity transitions for dating common mean breaks in panels},
  pdfauthor={Marco Reale, Chris Price and Blair Robertson},
  pdfkeywords={change point estimation, CUSUM, exact recovery, minimax localization, panel data, sparsity}
}
\setlist[enumerate]{leftmargin=*,itemsep=2pt,topsep=4pt}
\theoremstyle{plain}
\newtheorem{theorem}{Theorem}[section]
\newtheorem{proposition}[theorem]{Proposition}
\newtheorem{lemma}[theorem]{Lemma}

\theoremstyle{definition}

\newcommand{\R}{\mathbb R}
\newcommand{\E}{\mathbb E}
\newcommand{\Prb}{\mathbb P}
\newcommand{\ind}{\mathbf 1}

\newcommand{\argmax}{\operatorname*{arg\,max}}

\newcommand{\norm}[1]{\lVert #1\rVert}
\newcommand{\ov}{\operatorname{ov}}
\newcommand{\aff}{\operatorname{aff}}
\newcommand{\sgn}{\operatorname{sgn}}
\allowdisplaybreaks[2]

\title{\bfseries\LARGE Sharp sparsity transitions for dating\\[2pt]
  common mean breaks in panels}
\author{Marco Reale\qquad Chris Price\qquad Blair Robertson\\[6pt]
  \normalsize School of Mathematics and Statistics, University of Canterbury\\[2pt]
  \small Corresponding author\quad Marco Reale\quad
  \href{mailto:marco.reale@canterbury.ac.nz}{\texttt{marco.reale@canterbury.ac.nz}}}
\date{}

\begin{document}
\maketitle
\thispagestyle{plain}
\begin{abstract}
Suppose a small fraction of the series in a Gaussian panel change their means on the same date. How accurately can we identify that date if we do not know which series changed? We show that the probability of choosing the wrong date can tend to zero much more slowly than it would if the direction of the change were known. As the number of potentially affected series grows and their proportion vanishes, we determine the exact fraction of the optimal error exponent that can be retained in the worst case. At twice the critical signal level, for example, this fraction is one half. We also identify the boundary for exact recovery on a logarithmic scale and quantify the expected dating error when exact recovery fails. A single scan of soft-thresholded contrasts attains these bounds without splitting the sample. It requires no prior knowledge of the common noise variance, the number of affected series or the jump magnitudes.
\end{abstract}

\begingroup
\footnotesize
\noindent\textbf{Keywords}\quad Change point estimation, CUSUM, exact recovery, minimax localization, panel data, sparsity.\par
\smallskip
\noindent\textbf{Mathematics Subject Classification (2020)}\quad Primary 62M10, 62C20.\quad Secondary 62F12.
\par\endgroup
{\small\tableofcontents}
\clearpage

\section{Introduction}\label{sec:introduction-information-gap}

Suppose ten of ten thousand series change their means on the same date. If we know which ten changed, we can discard the rest. If we also know the relative sizes and signs of the jumps, we can combine the ten series into a single one. How much accuracy do we lose when we know only that at most ten series changed?

The example raises two questions. Can we identify the exact date with probability tending to one? If we can, how quickly does the probability of a mistake fall? We measure the speed of this decay by the negative logarithm of the error probability, which we call the error exponent. Our benchmark is the best exponent attainable when the direction of the jump is known. Exact recovery can be possible even when the ratio of the two exponents tends to zero.

\paragraph{What information matters?}
The \emph{support} is the set of series whose means change. Knowing a small set that contains the support lets us discard the remaining series. Knowing only how many series might change leaves us to identify the informative ones from the data. The cost of this uncertainty depends on the strength of the change relative to the size of the search.

\paragraph{The first transition concerns the error exponent.}
Consider $N$ series observed at $T$ dates with independent Gaussian noise of variance $\sigma^2$. Let $\delta$ be the jump vector, $s$ an upper bound on its number of nonzero entries and $D=\|\delta\|^2/\sigma^2$ the squared jump in noise units. We search dates between $\lambda T$ and $(1-\lambda)T$, where $0<\lambda<1/2$ is fixed. The smallest squared signal in a standardized contrast at the true date is approximately $\lambda(1-\lambda)TD$. Its ratio to the cost of locating $s$ unknown coordinates is
\[
 r_T^\star=\frac{\lambda(1-\lambda)TD}{2s\log(N/s)}.
\]
When the direction is known, the optimal negative log probability of a date error is asymptotic to $D/8$ as $D,T\to\infty$. The same Gaussian tail scale appears in the limiting distribution of the change-point maximum likelihood estimator with known means \citep[Theorem~3.1]{fjk2010}. If $s$ and $N/s$ also grow and $r_T^\star\to r>1$, the fraction of this exponent retained with unknown support is $1-1/r$ (Theorem~\ref{thm:sharp}). For example, at $r=2$ the best worst-case exponent is asymptotic to $D/16$. If we know a set of $s$ series containing the support, we retain the full $D/8$ at this signal level (Section~\ref{sec:known-sharp}). At or below $r=1$, the fraction retained with unknown support vanishes.

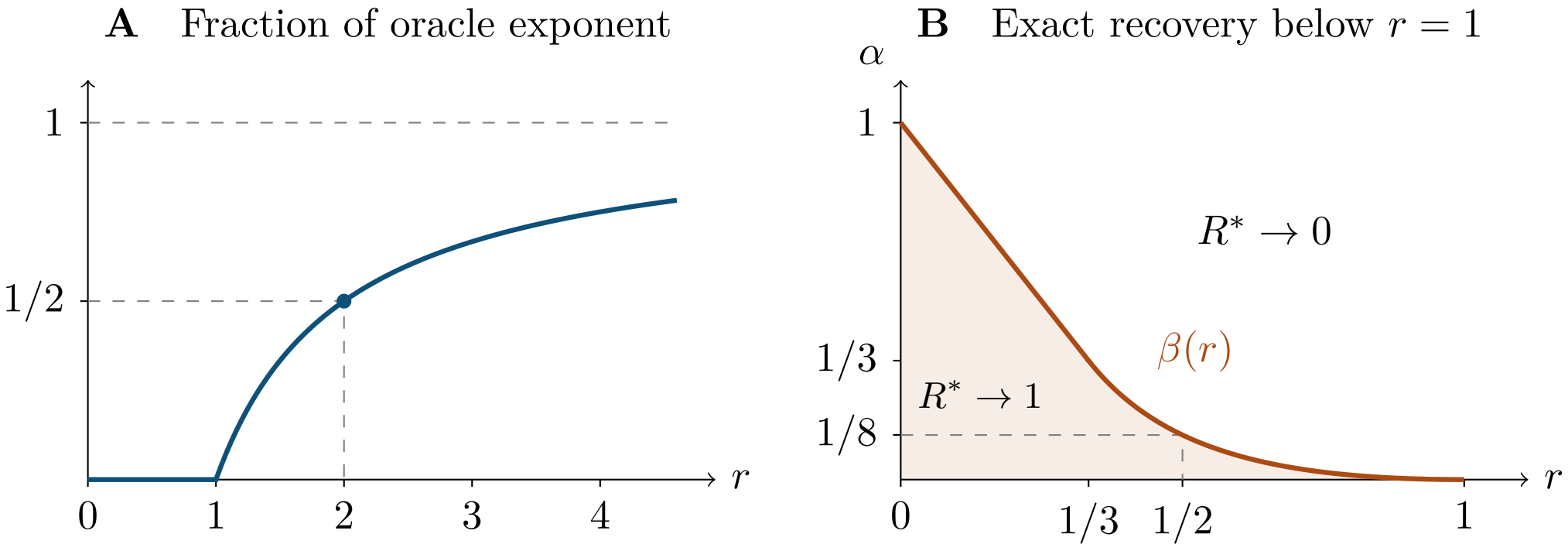
\begin{figure}[htbp]
\centering
\begin{tikzpicture}[x=2.19cm,y=3.05cm,font=\small]
\definecolor{ink}{RGB}{14,80,120}
\definecolor{ochre}{RGB}{171,74,19}
\draw[->] (0,0)--(2.45,0) node[right] {$r$};
\draw[->] (0,0)--(0,1.12);
\foreach \x/\l in {0/0,0.5/1,1/2,1.5/3,2/4}{\draw(\x,0)--++(0,-.02) node[below] {$\l$};}
\foreach \y/\l in {.5/{1/2},1/1}{\draw(0,\y)--++(-.03,0) node[left] {$\l$};}
\draw[dashed,gray] (0,1)--(2.3,1);
\draw[dashed,gray] (0,.5)--(1,.5)--(1,0);
\draw[ink,very thick] (0,0)--(.5,0) -- plot[domain=.5:2.3,samples=90] (\x,{1-.5/\x});
\fill[ink] (1,.5) circle(1.8pt);
\node[anchor=west] at (0,1.27){\textbf{A}\quad Fraction of oracle exponent};
\begin{scope}[xshift=6.95cm]
\fill[ochre!10] (0,0)--(0,1)--(.73333,.33333) -- plot[domain=.33333:1,samples=80] ({2.2*\x},{(1-\x)^2/(4*\x)})--cycle;
\draw[->] (0,0)--(2.45,0) node[right] {$r$};
\draw[->] (0,0)--(0,1.12) node[above left] {$\alpha$};
\foreach \x/\l in {0/0,.73333/{1/3},1.1/{1/2},2.2/1}{\draw(\x,0)--++(0,-.02) node[below] {$\l$};}
\foreach \y/\l in {.125/{1/8},.33333/{1/3},1/1}{\draw(0,\y)--++(-.03,0) node[left] {$\l$};}
\draw[dashed,gray] (0,.125)--(1.1,.125)--(1.1,0);
\draw[very thick,ochre] (0,1)--(.73333,.33333) -- plot[domain=.33333:1,samples=80] ({2.2*\x},{(1-\x)^2/(4*\x)});
\node at (1.42,.7) {$R^*\to0$};
\node at (.31,.24) {\footnotesize $R^*\to1$};
\node[ochre] at (1.15,.36) {$\beta(r)$};
\node[anchor=west] at (0,1.27){\textbf{B}\quad Exact recovery below $r=1$};
\end{scope}
\end{tikzpicture}
\caption{Two consequences of unknown support. Panel A gives the limiting fraction of the known-direction exponent for growing $s$. Panel B shows the strict sides of the exact recovery boundary for $\alpha_T\to\alpha$ under Theorem~\ref{thm:sub}. At $r=1/3$ the two branches have the same slope, $-2$. Either region in B is compatible with a zero fraction in A.}
\label{fig:phase}
\end{figure}

\paragraph{The second transition concerns exact recovery.}
Even if the ratio of the two exponents tends to zero, the smaller exponent can still diverge. Below the first transition, the growth of $D$ relative to $N/s$ determines whether the probability of a mistake tends to zero or to one. Theorems~\ref{thm:sub} and~\ref{thm:abs} locate this boundary and quantify the expected dating error on the scale of powers of $N/s$. Theorem~\ref{thm:fine} resolves part of the boundary on a finer scale. Figure~\ref{fig:phase} shows how the two transitions fit together. The limiting fraction in Theorem~\ref{thm:sharp} is sharp at the level of constants. For a fixed sparsity bound, as in the opening example, Proposition~\ref{prop:fixed} gives a different constant.

\paragraph{Why the two transitions arise.}
To compare neighbouring dates, set aside the single observation on which the two hypotheses disagree. The remaining data help identify the series that changed. Weak coordinates can be difficult to distinguish from noise even when their combined energy is large. An adversary can put almost $2s\log(N/s)$ units of squared contrast into such coordinates and concentrate the rest in one readily identifiable series. The first transition measures the contribution of that remaining energy. The second depends on how much information many individually uncertain coordinates can still contribute together.

\paragraph{Using all observations.}
For each date we take the largest of a collection of centred, soft-thresholded contrast norms. We then select the date with the highest score. All thresholds use the full panel. At nearby dates the two contrasts have strongly correlated noise. We exploit this dependence by conditioning on the sum of the two noise vectors. The difference of the scores at a common signal then has a Gaussian tail on precisely the scale needed to distinguish neighbours.

Trimming the search also gives us a way to estimate the common noise variance. Each end of the panel contains a block of observations with a constant mean. Within-block residuals are independent of the entire collection of contrasts. Estimating the variance from these residuals preserves the asymptotic rates and sharp constants (Theorem~\ref{thm:unknown-noise}).

\paragraph{Relation to earlier work.}
Classical work on segmentation and mean shifts includes \citet{sen1975,vostrikova1981,bai1997,fryzlewicz2014,rea2010}. Common panel breaks are studied by \citet{bai1998,zhang2010,bai2010,horvath2012,baltagi2017,bhattacharjee2017}. Detection asks whether a change occurred \citep{xianggao2026}. Dating requires distinguishing even adjacent dates. For adjacent dates the task is to classify the single observation between them. This connects the exact recovery boundary to sparse classification \citep{ipt,dj} (Section~\ref{sec:classification}).

For localization, \citet{verzelen2023} give a scalar benchmark and \citet{pilliat2023} give multiscale bounds. Sparse projection and plug-in methods include \citet{wang2018,kaul2021,kaul2025,liu2026}. For distributional changes, \citet{zhang2026} use cross-fitted refinement. Our sharp result concerns the worst-case probability of an incorrect integer date over arbitrary signed jump vectors of prescribed norm. We impose no minimum on an individual nonzero jump. The possibility of unequal jump sizes is important for the least favourable construction.

Several scans adapt to an unknown number of affected series. For detection, \citet{enikeeva2019} scan subsets of coordinates and \citet{liu2021} aggregate thresholded contrasts. The ESAC estimator of \citet{moen2024} uses thresholded contrasts to locate changes. Those results leave open whether maximizing the corresponding scores over dates would attain the sharp exponent in Theorem~\ref{thm:sharp}. We derive matching lower bounds and prove that one soft-threshold scan attains the sharp constant above the transition and the stated rates for weaker signals. Distances to nested cubes give the score the convexity and Lipschitz continuity used in the proofs.

Mixture methods combine evidence across series \citep{syz2011,fm2017}. We include a mixture in the simulations. Another approach pools squared cumulative sum (CUSUM) contrasts over all series \citep{korostelev2008,fischer2020,wangshao2023}. Such a criterion sees the length of a jump but cannot use its concentration on a few coordinates. Section~\ref{sec:information-gap} quantifies the resulting loss for every rotation-invariant dating rule.

Section~\ref{sec:main} states the results and outlines the proofs. Section~\ref{sec:lower} establishes the lower bounds. Section~\ref{sec:construction} constructs the scan, bounds its dating error, derives the sharp constant and treats an unknown noise level. The appendix gives the calculations for weaker signals. Sections~\ref{sec:information-gap} and~\ref{sec:numerics} compare the scan with pooling and other dating rules.

\section{The cost of unknown support}\label{sec:main}
\subsection{Model and losses}
For a single break we observe independent $N$-vectors
\[
 Y_t=\mu+\delta\ind\{t>b\}+e_t,\quad
 e_t\sim N_N(0,\sigma^2 I_N),\qquad 1\le t\le T.
\]
Here $\mu\in\R^N$ is unrestricted, $I_N$ is the identity matrix, and the noise standard deviation $\sigma>0$ is treated as known until Section~\ref{sec:unknown-noise}, where we show that estimating it preserves the asymptotic rates and sharp constants. The date $b$ indexes the last observation before the change. Fix $0<\lambda<1/2$ and set
\[
 \mathcal B_T=\{\lceil\lambda T\rceil,\ldots,\lfloor(1-\lambda)T\rfloor\},\qquad
 \Theta_s=\{(\mu,\delta,b): b\in\mathcal B_T,\ \|\delta\|_0\le s,\ \|\delta\|^2=\Delta\}.
\]
Here $\|\cdot\|$ is the Euclidean norm and $\|\delta\|_0$ counts the affected series. The sparsity bound $1\le s\le N$ and squared jump size $\Delta>0$ are fixed within each experiment but may vary with $T$. We assume $\mathcal B_T$ is nonempty. Our two minimax risks are
\[
 R^*=\inf_{\widehat b}\sup_{\Theta_s}\Prb(\widehat b\ne b),\qquad
 \mathcal A^*=\inf_{\widehat b}\sup_{\Theta_s}\E|\widehat b-b|,
\]
where both infima range over integer-valued estimates. Exact recovery means $R^*\to0$. The second risk records the distance in observations, including errors of more than one date.

Two signal measures play different roles. The squared jump in noise units, $D$, measures how well one observation distinguishes adjacent dates when the direction is known. The full panel provides information about that direction. We write $\kappa$ for the minimum squared contrast signal per potentially affected series, up to rounding of the trim endpoints. Specifically, set
\[
 D=\frac{\Delta}{\sigma^2},\quad w=\lambda(1-\lambda),\quad
 m=\frac Ns,\quad L=\log m,\quad
 \kappa=\frac{wTD}{s},\qquad r_T^\star=\frac{\kappa}{2L}.
\]
The ratio $r_T^\star$ is used only for $m>1$. At the true split the squared standardized mean contrast is $b(T-b)D/T$. Thus $\kappa$ is a lower bound on this quantity per potentially affected series. All logarithms are natural. We write $x\wedge y$ and $x\vee y$ for the minimum and maximum, and $\asymp$ for bounds in both directions up to positive constants.

\paragraph{One estimator throughout.}
All upper bounds for unknown support in Theorems~\ref{thm:sharp}--\ref{thm:fine} and Proposition~\ref{prop:fixed} use the same estimator. For each candidate date, form the standardized difference of the two sample means. Soft-threshold its coordinates at consecutive integer levels starting at zero. Subtract a noise benchmark and a small penalty from each resulting norm. The largest of these scores and zero is the score for the date. Take the earliest maximizing date. Equation~\eqref{eq:soft} gives the complete specification. The only inputs beyond the data are $\lambda$ and $\sigma$, and Section~\ref{sec:unknown-noise} removes the need for $\sigma$.

\subsection{How much of the oracle exponent survives?}
Unless stated otherwise, the results of Sections~\ref{sec:main}--\ref{sec:construction} assume $T,m,D\to\infty$ with fixed $\lambda$. Knowing the direction means knowing the unit vector $\delta/\sqrt{\Delta}$. Knowing the support means being given a set of size $s$ containing all nonzero entries of $\delta$.

\begin{theorem}[Sharp fraction of the oracle exponent]\label{thm:sharp}
If also $s\to\infty$ and $r_T^\star\to r\in[0,\infty]$, then
\begin{equation}\label{eq:sharp}
 \lim\frac{-\log R^*}{D/8}=
 \begin{cases}
 0,&0\le r\le1,\\
 1-1/r,&1<r<\infty,\\
 1,&r=\infty .
 \end{cases}
\end{equation}
With the unit vector $\delta/\sqrt{\Delta}$ supplied, the limit is one throughout. The scan in Section~\ref{sec:construction} attains the bound for $r>1$.
\end{theorem}

The transition occurs at $TD/s=2L/w$. Above it, a fixed limiting ratio $r>1$ preserves a positive fraction of the exponent. Recovering the full constant requires $r_T^\star\to\infty$. Below it, $-\log R^*$ can still diverge more slowly than $D$.

\subsection{Exact recovery below the oracle transition}

We now allow $s$ to be fixed or growing. To decide whether the error probability vanishes, we compare $D$ with a power of $m=N/s$. The exponent of that power is
\begin{equation}\label{eq:beta}
 \beta(r)=\max_{0\le u\le1}\{u-r u(1+u)\}=
 \begin{cases}
 1-2r,&0\le r\le1/3,\\
 (1-r)^2/(4r),&1/3<r<1,\\
 0,&r\ge1.
 \end{cases}
\end{equation}
\begin{theorem}[Exact dating on the logarithmic scale]\label{thm:sub}
Suppose $r_T^\star\to r\in(0,1]$. Put $\alpha_T=\log D/L$.
\begin{enumerate}
\item If $\limsup\alpha_T<\beta(r)$, then $R^*\to1$.
\item If $\liminf\alpha_T>\beta(r)$, then
\begin{equation}\label{eq:exp}
 -\log R^*=D\,m^{-\beta(r)+o(1)}\quad\text{and}\quad R^*\to0.
\end{equation}
\end{enumerate}
Both statements hold at $r=0$ if $\log(TD/s)=o(L)$.
The estimator in part 2 is the same scan as in Theorem~\ref{thm:sharp}.
\end{theorem}

At $r=1$ only part 2 can apply, since $\beta(1)=0$ and $D\to\infty$ makes $\alpha_T$ eventually positive. The strict inequalities leave $\alpha_T\to\beta(r)$ undecided on this scale. Section~\ref{sec:fine} treats part of this boundary at $r=0$.

\paragraph{Two panels with the same relative signal.}\label{ex:half} Let $m$ grow through the integers and set $s=m$, $N=m^2$, $T=\lfloor m^{1-\alpha}\log m\rfloor$, $D=s\log m/(wT)$. For both $\alpha=1/16$ and $\alpha=1/4$, $r_T^\star=1/2$ and the oracle fraction tends to zero. Since $\beta(1/2)=1/8$, the first sequence has $R^*\to1$, while in the second $-\log R^*=m^{1/8+o(1)}$.

\subsection{How far from the true date?}\label{sec:absolute}
If every estimator is likely to miss the date, the size of the miss becomes the informative quantity. In the next result $a_T=b_Tm^{o(1)}$ means $\log(a_T/b_T)/L\to0$.

\begin{theorem}[Expected absolute error]\label{thm:abs}
Assume $r_T^\star\to r\in[0,1)$ and $\limsup\alpha_T<\beta(r)$. At $r=0$ assume also $\log(TD/s)=o(L)$. Then
\begin{equation}\label{eq:absolute}
 \mathcal A^*=\left(T\wedge\frac{m^{\beta(r)}}{D}\right)m^{o(1)}.
\end{equation}
For \eqref{eq:absolute} only, one may relax $D\to\infty$ to $D>0$, retaining $T,m\to\infty$.

Under the assumptions of Theorem~\ref{thm:sub}, part 2, \eqref{eq:exp} holds with $\mathcal A^*$ in place of $R^*$. For $s\to\infty$ and $r>1$ the same substitution holds in \eqref{eq:sharp}.
\end{theorem}

Return to the two sequences with $r=1/2$. For $\alpha=1/16$ the minimax expected distance is $m^{1/16+o(1)}$ observations, whereas for $\alpha=1/4$ it tends to zero exponentially in a positive power of $m$. Appendix~\ref{app:absolute} proves \eqref{eq:absolute}. For successful recovery see Section~\ref{sec:construction} and Appendix~\ref{app:soft}.

\subsection{A finer transition for slowly growing signals}\label{sec:fine}
When $\kappa=wTD/s\to\infty$ but $\kappa=o(L)$, Theorems~\ref{thm:sub} and~\ref{thm:abs} assign the same power of $m$ to all such signals. Yet a factor exponential in $\kappa$ can decide whether recovery is possible. The bounds can be matched at this finer scale.

\begin{theorem}[Sublogarithmic signal per series]\label{thm:fine}
Let $T,m\to\infty$, $D>0$, $\kappa\to\infty$ and $\kappa=o(L)$. Put
\[
 z_T=\frac{\log(m/D)}{\kappa},\qquad Q_0=\frac{m}{D}\exp(-\kappa).
\]
If $\liminf z_T>1$, then $R^*\to1$ and
\[
 \mathcal A^*=(T\wedge Q_0)\exp\{o(\kappa)\}.
\]
If $\limsup z_T<1$, then $R^*\to0$ and
\[
 -\log R^*=\frac{D}{m}\exp\{\kappa+o(\kappa)\}.
\]
The latter formula also holds for $-\log\mathcal A^*$.
\end{theorem}

For example, let $m$ range over positive integers and take $T=m$, $\kappa=\sqrt{\log m}$, $s$ the nearest integer to $wm^2e^{-z\kappa}/\kappa$, $N=ms$ and $D=s\kappa/(wm)$, for fixed $z>0$. All these sequences have $r=0$ and $\alpha_T\to1$. For $z=1/2$ the negative log miss probability grows as $\exp\{(1/2+o(1))\kappa\}$. For $z=3/2$ the minimax expected distance grows at that rate and the miss probability tends to one.

The proof in Appendix~\ref{app:fine} retains the dependence on $\kappa$ in the posterior calculation. The strict inequalities leave the critical window $z_T\to1$ open.

\subsection{A fixed number of affected series}
\begin{proposition}[Fixed support bound]\label{prop:fixed}
Let $s=s_0$ be fixed and $r_T^\star\to r\in[0,\infty]$. For $1<r\le\infty$ the limit in \eqref{eq:sharp} is
\[
 1-\frac{s_0-1}{s_0 r}.
\]
For $r<1$ it is zero. At $r=1$ there is no universal limit determined by $r$ alone.
\end{proposition}

For fixed $s_0$ and $0<r<1$, we have $D=O(L/T)$, so $\alpha_T\to0$ and Theorem~\ref{thm:sub} gives $R^*\to1$. The discontinuity at $r=1$ has a simple explanation. Above the threshold at least one coordinate must be large. With $s_0=1$ this coordinate carries the entire jump. With $s_0>1$ the adversary can still place energy just below the threshold in the other $s_0-1$ coordinates. As $s_0$ grows the cost of setting aside one coordinate vanishes.

Table~\ref{tab:fractions} compares support sizes at the same limiting signal ratio. The known-set row follows from Section~\ref{sec:known-sharp} since $TD/s\to\infty$ in all three columns. Sections~\ref{sec:lower} and~\ref{sec:construction} prove Proposition~\ref{prop:fixed}.

\begin{table}[htbp]
\caption{Limiting fraction of the known-direction exponent $D/8$ retained at three signal ratios. A zero denotes a vanishing fraction of the exponent.}
\label{tab:fractions}
\centering
\begin{tabular}{lccc}
\toprule
Information available & $r=1/2$ & $r=2$ & $r=4$\\
\midrule
Unknown support, $s=1$ & $0$ & $1$ & $1$\\
Unknown support, $s=2$ & $0$ & $3/4$ & $7/8$\\
Unknown support, $s=5$ & $0$ & $3/5$ & $4/5$\\
Unknown support, $s\to\infty$ & $0$ & $1/2$ & $3/4$\\
Known set of $s$ containing the support & $1$ & $1$ & $1$\\
\bottomrule
\end{tabular}
\end{table}

\subsection{Connection with sparse classification}\label{sec:classification}
We can now isolate the part of the dating problem that has an exact counterpart in classification.
Given all observations except the one distinguishing two adjacent dates, the decision is a classification problem. The boundary in Theorem~\ref{thm:sub} has a classical counterpart in sparse classification \citep{ipt,dj}. To compare variables, take $L/\log N\to p$, $\log T/\log N\to\gamma\in(0,1)$ and $0<r<1$, with $(1-\gamma)/2<p<1-\gamma$. Then $\alpha_T\to(1-p-\gamma)/p$. Set $u=p/(1-\gamma)$. Solving $(1-p-\gamma)/p=\beta(r)$ gives
\[
 rp=(1-\gamma)
 \begin{cases}
 u-\tfrac12,&1/2<u\le3/4,\\
 (1-\sqrt{1-u})^2,&3/4<u<1.
 \end{cases}
\]
To compare this curve with Scenario~C of \citet[preprint, Section~1.2, equations (1.8)--(1.9)]{ipt}, identify their sparsity exponent with $p$ and set $x^2=2rp$. Their rescaled parameters are then $\beta^*=u$ and $x^*=x/\sqrt{1-\gamma}$. Multiplying the two branches above by $2/(1-\gamma)$ gives $(x^*)^2=2u-1$ and $(x^*)^2=2(1-\sqrt{1-u})^2$, respectively. Taking positive square roots gives exactly their boundary $x^*=\phi(\beta^*)$.

The correspondence extends to the exponent itself. Let $\delta_{\rm FJY}$ denote the exponent in the analysis of Fisher's separation by \citet[equations (2.9)--(2.11)]{fjy2013}. Substituting $p$ for their sparsity exponent and $pr$ for their signal parameter gives
\[
 \frac{2\delta_{\rm FJY}(p,pr)}{p}-1
 =\begin{cases}
 1-2r,&0<r\le 1/3,\\
 (1-r)^2/(4r),&1/3<r<1
 \end{cases}
 =\beta(r).
\]
The two branches also appear in the threshold choice in Appendix~\ref{app:soft}. These identities explain the form of the weak-signal exponent. To obtain minimax dating bounds, we must also control the search over dependent dates with an unknown baseline, uniformly over deterministic jumps whose coordinates may differ in sign and magnitude. Above the transition, Theorem~\ref{thm:sharp} quantifies the fraction of the known-direction exponent that survives this search with unknown support.

\subsection{How the proofs fit together}
Consider dates $b$ and $b+1$. Only the observation at $b+1$ changes its distribution between the two hypotheses. How useful that observation is depends on how much the rest of the panel reveals about the jump direction. This perspective gives the lower bounds. The estimator uses all observations together. Its analysis separates the change in the score due to a weaker signal at the wrong date from the change due to noise.

\paragraph{Above the first transition.}
Section~\ref{sec:lower} hides almost $2sL$ units of squared contrast in weak coordinates when $s$ grows. To match this bound, it is the local slope of the score that matters. The score behaves on the signal ray like distance to a cube of radius $\sqrt{2L}$. Projecting along the outward normal loses at most $2(s-1)L$ units of energy at the true signal. The difference of one coordinate explains the correction at fixed sparsity.

\paragraph{Below the first transition.}
Even a coordinate whose identity is uncertain can help. Lemma~\ref{lem:post} measures this contribution by the chance that two independent draws from the posterior agree. Lemma~\ref{lem:gap} recovers the same power of $m$ by choosing a threshold that balances weak signals against noise. The two calculations give $D m^{-\beta(r)}$ on the power scale. Appendix~\ref{app:fine} keeps the smaller exponential factors that matter when $\kappa=o(L)$.

\paragraph{From errors to distances.}
At a separation of $h$ observations, the lower bound accumulates information over the $h$ disputed observations. On the upper side, the noise in the score difference has scale $\sqrt{h/T}$. A maximal inequality controls an entire interval at that scale. This prevents the number of candidate dates from inflating the expected distance.

\section{Lower bounds from neighbouring dates}\label{sec:lower}
If even two neighbouring dates are difficult to distinguish, no search over the full panel can reliably recover the date. To show that the error probability tends to one, we need several competing dates. We treat both cases by reserving the observations on which the candidates disagree and measuring how well the remaining data identify the affected series.

Divide the observations by $\sigma$, and put $\vartheta=\delta/\sigma$. Thus $\norm{\vartheta}^2=D$. For densities $p,q$ write $\ov(P,Q)=\int\min(p,q)$ and $\aff(P,Q)=\int\sqrt{pq}$. Equal-prior binary testing has risk $\ov/2$. Cauchy--Schwarz gives
\[
 \ov\ge1-\sqrt{1-\aff^2}\ge\tfrac12\aff^2.
\]
Affinities multiply for product measures. Overlaps are supermultiplicative, by taking the product of pointwise minima. We use the latter property to keep the sharp Gaussian constant on the visible part.

\subsection{One hidden coordinate}
In a block of $M$ candidate series let $J$ be uniform on $\{1,\ldots,M\}$. Given $J$, the training statistic $X$ has distribution $N_M(\nu e_J,I_M)$, where $\nu\ge0$ and $e_j$ is the $j$th coordinate vector in this block. Let $p_j=\Prb(J=j\mid X)$ and $C_M=\E\sum_j p_j^2$. This is also $\E p_J$, by conditioning. Thus $C_M$ is the expected posterior mass assigned to the true coordinate. With no information it equals $1/M$. Perfect identification would give one.

Why use the sum of squared probabilities? Given the training data, two independent draws from the posterior agree with probability $\sum_jp_j^2$. In the likelihood calculation below, terms involving distinct coordinates cancel after centring. Only these agreements remain. To control them we use a fractional moment of a likelihood ratio. When $\nu^2/(2\log M)$ tends to a value above $1/3$, the second moment gives too much weight to rare large observations.

\begin{lemma}[Posterior overlap]\label{lem:post}
For every $M\ge1$, $\nu\ge0$ and $0\le u\le1$,
\[
 C_M\le 6 M^{-u}\exp\{u(1+u)\nu^2/2\}.
\]
In particular, if $M\to\infty$ and $\nu^2/(2\log M)\to a\in[0,1)$, then $C_M\le M^{-\beta(a)+o(1)}$.
\end{lemma}
\begin{proof}
Under the pure-noise law $P_0=N_M(0,I_M)$ put $W_i=e^{\nu X_i-\nu^2/2}$ and $S=\sum_i W_i$. The mixture has likelihood ratio $S/M$ and $p_i=W_i/S$. By symmetry,
\[
 C_M=\E_0[W_1p_1],\qquad b_u=M^{-u}\E_0 W_1^{1+u}
 =M^{-u}e^{u(1+u)\nu^2/2}.
\]
We may assume $b_u\le1$. On $S\ge M/2$, $p_1\le(2W_1/M)^u$, so this event contributes at most $2b_u$.

For the other event, truncate the weights at $M$ and let $\bar W=M^{-1}\sum_i(W_i\wedge M)$. Since $\E_0 W_i=1$, the bias $1-\E_0\bar W$ is at most $b_u$ by the moment bound on $W_i>M$. Independence and $(W_i\wedge M)^2\le M^{1-u}W_i^{1+u}$ give $\operatorname{Var}_0(\bar W)\le b_u$. By symmetry and $p_1\le1$, the remaining contribution is at most
\[
 \E_0[(S/M)\ind\{S<M/2\}]
 \le\tfrac12 P_0(\bar W<1/2)
 \le2\E_0(1-\bar W)^2\le4b_u.
\]
Optimizing over $u$ gives \eqref{eq:beta} in the exponent.
\end{proof}

\subsection{From support uncertainty to date uncertainty}
We now use the posterior overlap to bound the information available for dating. Split the panel into observations whose distributions agree across the candidate dates and observations whose distributions differ. The first group plays the role of the training data in Lemma~\ref{lem:post}. The second group determines how well we can distinguish the dates given that training data. This split is used only in the lower bound.

Fix a positive integer $h$ and put $b_0=\lceil\lambda T\rceil$. Consider the $h+1$ possible dates $b_0,\ldots,b_0+h$, eventually all admissible. Reserve the $h$ observations at times $b_0+1,\ldots,b_0+h$. For every candidate date use the same standardized baseline
\[
 -\frac{T-b_0-h}{T-h}\vartheta,\qquad
 B=\frac{b_0(T-b_0-h)}{T-h}=wT+O_h(1).
\]
Outside the reserved interval the mean profiles agree for all candidate dates and are centred over these $T-h$ observations. In a block with a single positive jump $d$ at a uniform position, projection onto the normalized outside step yields Lemma~\ref{lem:post} with $\nu=d\sqrt B$. All remaining outside components are independent pure noise. This sufficiency calculation uses the unrestricted baseline.

Conditional on the outside observations, the reserved block has density relative to standard Gaussian noise $Q$ of the form
\[
 f_v(y)=\sum_{j=1}^M p_j \exp\{v^\top y_j-\norm v^2/2\},
 \qquad \norm v^2\le h d^2 ,
\]
where $y_j\in\R^h$ and $v$ depends on the date. Since the $y_j$ are independent under $Q$,
\[
 \int(f_v-1)^2\,dQ=(e^{\norm v^2}-1)\sum_j p_j^2.
\]
For any two dates, apply the triangle inequality to the square-root densities through $1$, then use $(\sqrt f-1)^2\le(f-1)^2$. Averaging over their common outside law gives the joint block affinity $A$ satisfying
\begin{equation}\label{eq:aff}
 1-A\le 2(e^{hd^2}-1)C_M .
\end{equation}
Only the $h$ reserved observations enter the exponential in \eqref{eq:aff}. The other $T-h$ observations enter through $C_M$. Keeping these two contributions separate preserves the transition constant.

Let $D_{\rm hid}=qd^2$ be the total energy of $q$ independent blocks. Assume that
\[
 \log M/L\to1,\qquad Bd^2/(2\log M)\to a<1,\qquad d^2=o(L).
\]
By \eqref{eq:aff}, $1-A=o(1)$. Thus the product affinity satisfies
\begin{equation}\label{eq:hid}
 -\log\aff_{\rm hid}\le 4h D_{\rm hid}\, e^{hd^2} C_M
 \le D_{\rm hid}\,m^{-\beta(a)+o(1)}.
\end{equation}
Indeed $-\log A\le2(1-A)$ for $A$ sufficiently close to one. The estimate is uniform over the finitely many pairs for fixed $h$. No growth constraint on $q$ was used. When $h$ grows in Appendices~\ref{app:absolute} and~\ref{app:fine}, we use only the first inequality in \eqref{eq:hid}. It remains valid whenever $(e^{hd^2}-1)C_M=o(1)$ by \eqref{eq:aff}.

\subsection{The lower risk bounds}
\paragraph{Below the transition.}
If $r<1$, take $q=s$, $M=\lfloor N/s\rfloor$ and $d^2=D/s$. Then $d^2=O(L/T)=o(L)$, and $a=r$. Unused coordinates are pure noise. With $h=1$, \eqref{eq:hid} and binary testing yield
\begin{equation}\label{eq:binary}
 R^*\ge\tfrac14\exp\{-D\,m^{-\beta(r)+o(1)}\}.
\end{equation}
This proves the zero fraction for $r<1$. If $\limsup\alpha_T<\beta(r)$ then for each fixed $h$, all the joint mixtures have total variation distance $o(1)$ from the first, by \eqref{eq:hid}. Under a uniform prior on the $h+1$ dates, the average probability of getting the date right is at most $1/(h+1)+o(1)$, since the corresponding decision events are disjoint under the first law. First let $T\to\infty$, then $h\to\infty$. This proves the first assertion of Theorem~\ref{thm:sub}.

\paragraph{Above and at the transition.}
For $1\le r<\infty$ and $s\to\infty$, set $h=1$, reserve one known coordinate, and use $q=s-1$ hidden blocks of size $M=\lfloor (N-1)/(s-1)\rfloor$. For fixed $0<\epsilon<1$, put
\[
 d^2=\frac{2(1-\epsilon)\log M}{B},\qquad
 D_{\rm vis}=D-(s-1)d^2 .
\]
The visible squared jump is eventually positive and $D_{\rm vis}/D\to1-(1-\epsilon)/r$. Give the known coordinate the fixed positive jump $\sqrt{D_{\rm vis}}$. Every realization has exactly the prescribed norm and at most $s$ active series. The visible-coordinate distributions differ at a single time, so their overlap is $2\Phi(-\sqrt{D_{\rm vis}}/2)$, where $\Phi$ is the standard normal cdf. The hidden overlap is at least $\frac12\exp\{-o(D)\}$ by \eqref{eq:hid}. Multiplying the two overlaps and applying binary testing gives
\[
 \limsup\frac{-\log R^*}{D/8}\le1-\frac{1-\epsilon}{r}.
\]
Let $\epsilon\downarrow0$ after taking the limit. This proves the converse at $r=1$ as well. For $r=\infty$, or for any $r$ when the direction is given, compare adjacent dates with one fixed jump and a common baseline. The risk is at least $\Phi(-\sqrt D/2)$, with negative log $D/8+o(D)$. This also supplies the converse in \eqref{eq:exp} at $r=1$.

For $s=s_0$ fixed and $1<r<\infty$, the same construction with $s_0-1$ hidden blocks gives a hidden energy fraction tending to $(1-\epsilon)(s_0-1)/(s_0r)$, since $\log M/L\to1$ for $s_0>1$. When $s_0=1$ use the fixed-jump comparison. This proves the converse in Proposition~\ref{prop:fixed}.

\section{One scan for all signal strengths}\label{sec:construction}
\subsection{The estimator}
The scan makes two comparisons. At each date it compares thresholds to find a score that reflects the strength of the change. It then compares these scores across dates. To analyse the second comparison, we first describe how the mean and the noise of the contrast vary with the candidate date.

Put $X_t=Y_t/\sigma$ and write $\overline X_{i:j}$ for the average from $i$ through $j$. For any split $1\le k<T$ define
\[
 U_k=\sqrt{\frac{k(T-k)}T}\left(\overline X_{k+1:T}-\overline X_{1:k}\right),
 \qquad v_k=\frac{k(T-k)}T,\quad \eta_b=\sqrt{v_b}\vartheta .
\]
The marginal law of $U_k$ is $N_N(\rho_{kb}\eta_b,I_N)$. For $i=\min(k,b)$, $j=\max(k,b)$,
\begin{equation}\label{eq:rho}
 \rho_{kb}=\sqrt{\frac{i(T-j)}{j(T-i)}},\qquad
 1-\rho_{kb}=\frac{T|k-b|}{j(T-i)(1+\rho_{kb})}\ge\frac{|k-b|}{2T}.
\end{equation}
These identities follow by taking inner products of the centred unit step vectors. Write $\eta=\eta_b$, $E=\norm\eta^2=v_bD$ and $U_k=\rho_{kb}\eta+Z_k$. The $Z_k$ are jointly Gaussian with zero mean and $\operatorname{Cov}(Z_k,Z_l)=\rho_{kl}I_N$, using \eqref{eq:rho} for any two dates. For trimmed dates, $1-\rho_{kl}\asymp_\lambda |k-l|/T$ when $k\ne l$.

Let $Z\sim N_N(0,I_N)$, let $G_0\sim N(0,1)$ and write $x_+=\max(x,0)$. For a real threshold $j\ge0$ put
\[
 S_j(x)_i=\sgn(x_i)(|x_i|-j)_+,\quad
 H_j(x)=\norm{S_j(x)},\quad b_j=\sqrt{N\E(|G_0|-j)_+^2}.
\]
Thus $H_j$ is distance to $[-j,j]^N$ and
$b_j^2=2N[(1+j^2)\Phi(-j)-j\phi(j)]$, where $\Phi$ and $\phi$ are the standard normal distribution function and density. Set
$J=\lceil 2\sqrt{\log(eN)}\rceil$ and $p_j=\tfrac14\log(1+j)$. We use integer thresholds in the scan,
\begin{equation}\label{eq:soft}
 F(x)=\max\left\{0,\max_{j=0,\ldots,J}\big(H_j(x)-b_j-p_j\big)\right\},
 \qquad \widehat b=\min\argmax_{k\in\mathcal B_T} F(U_k).
\end{equation}
At $j=0$ all coordinates enter. Larger $j$ suppress small contrasts. Subtraction of $b_j$ puts the norms on a common noise scale. The algorithm takes $O(TN\sqrt{\log(eN)})$ operations using running sums. There is no search for a training window.

Each $H_j$ is even, convex and 1-Lipschitz, so $F$ is too. For fixed $x$ put $V_j=H_j(x+Z)-\E H_j(x+Z)$ and $V^*=\max\{0,\max_{0\le j\le J}(V_j-p_j)\}$. The Gaussian concentration inequality for Lipschitz functions \citep[Theorem~5.5]{blm2013} gives $\E e^{aV_j}\le e^{a^2/2}$ for every $a\in\R$. Taking $a=5$ makes the penalty weights summable and gives
\[
 \E e^{5V^*}\le 1+e^{25/2}\sum_{j=0}^{J}(1+j)^{-5/4}\le 6e^{25/2},
\]
since $1+\int_1^\infty y^{-5/4}\,dy=5$. Jensen's inequality gives $\E V^*\le 5/2+(\log 6)/5<3$. Using $\E H_j(Z)\le b_j$ and bounding the centred maximum by $V^*$ gives
\begin{equation}\label{eq:noise}
 \E F(Z)\le 3,\qquad
 \E F(x+Z)\le 3+\max\left\{0,\max_{0\le j\le J}(\E H_j(x+Z)-b_j)\right\}.
\end{equation}
For any penalty $p_j=c\log(1+j)$ with fixed $c>0$, choosing $a>1/c$ gives a bound depending only on $c$. For $j$ of order $\sqrt L$ this penalty is $o(\sqrt L)$, even when only one series changes.

\subsection{Controlling all dates by the mean score increase}
For a convex 1-Lipschitz function $f$ define
\[
 \mathcal Y_k(x)=f(x+Z_k),\qquad G_f(\eta)=\E f(\eta+Z)-\E f(Z).
\]
If $f$ is even then $G_f(\eta)\ge0$ by symmetry and convexity. We first bound fluctuations with the input signal $x$ held fixed.

\begin{lemma}[Score increments]\label{lem:increment}
For a fixed $x$, distinct dates $k,l\in\mathcal B_T$ and $u>0$,
\begin{equation}\label{eq:increment}
 \Prb\{\mathcal Y_k(x)-\mathcal Y_l(x)\ge u\}
 \le \exp\{-u^2/[4(1-\rho_{kl})]\}.
\end{equation}
For every integer $1\le H\le T$,
\begin{equation}\label{eq:maximum}
 \Prb\left\{\max_{\substack{k\in\mathcal B_T\\|k-b|\le H}}
 |\mathcal Y_k(x)-\mathcal Y_b(x)|\ge u\right\}\le C_\lambda e^{-c_\lambda u^2T/H}.
\end{equation}
\end{lemma}
\begin{proof}
Write $A=(Z_k+Z_l)/2$ and $V=(Z_k-Z_l)/2$. They are independent Gaussian vectors and $\operatorname{Cov}(V)=(1-\rho_{kl})I_N/2$. Given $A$, the difference $f(x+A+V)-f(x+A-V)$ is an odd, 2-Lipschitz function of $V$. Its conditional mean is zero. Gaussian concentration yields \eqref{eq:increment}. This step needs only the Lipschitz property.

To prove \eqref{eq:maximum}, work on one side of $b$ and let $2^q$ be the least power of two strictly larger than $H$. For a distance $d\le H$ round $d$ down to a multiple of $2^{q-i}$ for $i=0,\ldots,q$. These distances start at zero and end at $d$. All intermediate dates are admissible. At level $i\ge1$ there are at most $2^i$ distinct nonzero steps, each of length $2^{q-i}\le2H/2^i$. Allocate to them the threshold $a u 2^{-i/4}$, where $a\sum_{i\ge1}2^{-i/4}=1$. A deviation of size $u$ requires a step exceeding or equalling its threshold. Applying \eqref{eq:increment} in both directions and on both sides gives the bound
\[
 4\sum_{i\ge1}2^i\exp\{-c_\lambda(u^2T/H)2^{i/2}\}.
\]
For $u^2T/H\ge1$ this is bounded by the right side of \eqref{eq:maximum}, by factoring out half the exponent. Otherwise use the probability bound one.
\end{proof}

\begin{proposition}[Localization by a convex score]\label{prop:tail}
Let $\widehat b_f$ maximize $f(U_k)$ over the trimmed dates. If $G=G_f(\eta)>0$, then for every integer $h\ge1$,
\begin{equation}\label{eq:tail}
 \Prb(|\widehat b_f-b|\ge h)\le C_\lambda e^{-c_\lambda hG^2/T},
 \qquad
 \E|\widehat b_f-b|\le T\wedge\frac{C_\lambda}{e^{c_\lambda G^2/T}-1}.
\end{equation}
The constants depend only on $\lambda$. The bounds hold at every sample size with a nonempty search set.
\end{proposition}
\begin{proof}
With probability at least $1-C_\lambda e^{-c_\lambda G^2}$,
\[
 \mathcal Y_k(\eta)-\mathcal Y_k(0)\ge G/2\quad\text{for every }k\in\mathcal B_T.
\]
Indeed, at $b$ the difference is 2-Lipschitz in $Z_b$ with mean $G$, so it is at least $3G/4$ except with probability $e^{-G^2/128}$. Apply \eqref{eq:maximum} with $H=T$, $u=G/8$ at both inputs $\eta$ and $0$.

Writing $\rho=\rho_{kb}$, convexity gives
\[
 f(U_b)-f(U_k)\ge \mathcal Y_b(\eta)-\mathcal Y_k(\eta)
                     +(1-\rho)\{\mathcal Y_k(\eta)-\mathcal Y_k(0)\}.
\]
On the preceding event a winning date at distance in $[l,2l)$ requires an increment $\mathcal Y_k(\eta)-\mathcal Y_b(\eta)\ge lG/(4T)$. By \eqref{eq:maximum} with $H=2l\wedge T$ this costs at most $C_\lambda e^{-c_\lambda lG^2/T}$. Sum over $l=h,2h,4h,\ldots$ up to $T$. For $hG^2/T\ge1$ the sum and the exceptional probability are bounded by the first expression in \eqref{eq:tail}, after changing constants. For smaller arguments enlarge $C_\lambda$. Summation over $h$ gives the expectation bound.
\end{proof}

This proposition reduces the weak-signal problem to a single Gaussian vector. For instance, if $G_F(\eta)^2\ge TW$, the expected distance is at most $C_\lambda/W$ for every $W>0$. If $W\to\infty$, both losses are at most $C_\lambda e^{-c_\lambda W}$. Appendix~\ref{app:sparse} computes the required gaps. 

\subsection{A local slope gives the sharp exponent}
Proposition~\ref{prop:tail} compares the mean score at the true signal with its value under pure noise. An adjacent date retains almost all the signal, so this global comparison gives limited information about the leading constant. We instead compare the mean score at $\eta$ with its value a short distance back along the same ray. Convexity turns this single comparison into a bound for every nearby date.

\begin{lemma}[Local comparison]\label{lem:local}
Let $f$ be convex and 1-Lipschitz, $T,D\to\infty$ and $\gamma\in(0,1]$. Assume $G_f(\eta)\ge c\sqrt E$ for some $c>0$ and that for each $0<u<\sqrt\gamma$ there is a fixed $v\in(0,1)$ such that
\begin{equation}\label{eq:secant}
 \liminf\ \inf_{\Theta_s}
 \frac{\E f(\eta+Z)-\E f(v\eta+Z)}{(1-v)\sqrt E}>u.
\end{equation}
Assume that the gap bound $G_f(\eta)\ge c\sqrt E$ and \eqref{eq:secant} hold uniformly over $\Theta_s$ and any supplied direction, support set or other fixed index of $f$. Then
\[
 \liminf\frac{-\log\sup_{\Theta_s}\E|\widehat b_f-b|}{D/8}\ge\gamma.
\]
\end{lemma}
\begin{proof}
Fix $u,v$ as in \eqref{eq:secant}. For each $k$, the secant
$(\mathcal Y_k(\eta)-\mathcal Y_k(v\eta))/(1-v)$ is $2/(1-v)$-Lipschitz in $Z_k$. By the strict margin in \eqref{eq:secant} it is at least $u\sqrt E$ except with probability $e^{-c_{u,v}E}$ for all sufficiently large experiments. If $1\le d=|k-b|\le\sqrt T$, then $\rho=\rho_{kb}\ge v$ uniformly for large $T$. Convexity along the ray gives, on this event,
\[
 \mathcal Y_k(\eta)-\mathcal Y_k(\rho\eta)
 \ge\frac{1-\rho}{1-v}\{\mathcal Y_k(\eta)-\mathcal Y_k(v\eta)\}
 \ge(1-\rho)u\sqrt E .
\]
For $k$ to beat or tie $b$, the increment $\mathcal Y_k(\eta)-\mathcal Y_b(\eta)$ must cover this loss. By \eqref{eq:increment},
\[
 \Prb\{f(U_k)\ge f(U_b)\}
 \le e^{-c_{u,v}E}+\exp\{-(1-\rho)u^2 E/4\}.
\]
This union bound needs no independence. By \eqref{eq:rho},
\[
 \frac{(1-\rho)E}{4}=\frac{dD}{8}
       \frac{2b(T-b)}{\max(k,b)(T-\min(k,b))(1+\rho)}
       =(1+o(1))\frac{dD}{8}
\]
uniformly in this range. Crucially, the error in the local slope was multiplied by $1-\rho$, even at distance one.

Weight the pairwise bounds by $d$ and sum. Since $E\ge wTD$, the exceptional terms total at most $2T^2e^{-c_{u,v}wTD}$. The other terms sum to at most $2z/(1-z)^2$ with $z=\exp\{-(u^2-o(1))D/8\}$. For larger distances use $T$ times the probability in \eqref{eq:tail} at $h=\lfloor\sqrt T\rfloor+1$, at most $CTe^{-c'\sqrt T D}$. Both remainders are $o(e^{-MD})$ for every fixed $M$. Let $u$ increase to $\sqrt\gamma$.
\end{proof}

\subsection{How much slope survives thresholding?}
The scan maximizes over many thresholds, but its mean along the signal ray can be approximated using just one. The key threshold is the one at which the expected squared contribution from all noise coordinates is at most $s$. Put $t=\sqrt{2L}$ and $B(z)=H_t(z\eta)$ for $0\le z\le1$.

\begin{lemma}[Approximation on the signal ray]\label{lem:approx}
If $r_T^\star\to r\in(1,\infty]$, then
\begin{equation}\label{eq:cube}
 \E F(z\eta+Z)=B(z)+o(\sqrt E)
\end{equation}
uniformly in $z\in[0,1]$ and $\Theta_s$.
\end{lemma}
\begin{proof}
Take a set $S$ of $s$ coordinates containing the support. For a lower bound choose $j=\lceil t\rceil\le J$. Jensen's inequality and the effect of rounding on $S$ give
\[
 \E F(z\eta+Z)\ge H_j(z\eta)-b_j-p_j
                 \ge B(z)-\sqrt s-b_j-p_j.
\]
For $x\ge0$, $\phi(j+x)\le e^{-j^2/2}\phi(x)$, so $b_j^2\le Ne^{-j^2/2}\le s$. The losses are $o(\sqrt E)$ since $E\ge2r_T^\star sL$.

First take $r<\infty$, so $E\asymp sL$ uniformly. By \eqref{eq:noise} it suffices to bound $\E H_j(z\eta+Z)-b_j$ for each $j$. For $j<t-L^{1/4}$, integrating the normal density on $[j+1,j+2]$ gives
\[
 b_j^2\ge cN e^{-(j+2)^2/2}, \qquad b_j^2/(sL)\longrightarrow\infty
\]
uniformly, since $L-(t-L^{1/4}+2)^2/2$ grows as $\sqrt{2}L^{3/4}$. On $S$ the squared excess is bounded by the squared observation. Off $S$ there is only noise. Consequently
\[
 \E H_j(z\eta+Z)-b_j\le\sqrt{b_j^2+E+s}-b_j
 \le(E+s)/b_j=o(\sqrt E).
\]
For $j\ge t-L^{1/4}$, use the triangle inequality across the two sets and Lipschitz continuity on $S$ to get
\[
 \E H_j(z\eta+Z)-b_j\le H_j(z\eta)+\sqrt s
 \le B(z)+(L^{1/4}+1)\sqrt s.
\]
Here the expected noise norm after thresholding off $S$ is at most $b_j$. This proves the upper bound. For $r=\infty$, use $\E F(z\eta+Z)\le z\sqrt E+C$ and $B(z)\ge z\sqrt E-t\sqrt s$. Now $t\sqrt s=o(\sqrt E)$.
\end{proof}

\begin{proposition}[One scan above the transition]\label{prop:scan}
Let $r_T^\star\to r\in(1,\infty]$. For $s\to\infty$ put $\gamma=1-1/r$, and for $s=s_0$ fixed put $\gamma=1-(s_0-1)/(s_0r)$. Then the estimator in \eqref{eq:soft} satisfies
\[
 \lim\frac{-\log\sup_{\Theta_s}\Prb(\widehat b\ne b)}{D/8}
 =\lim\frac{-\log\sup_{\Theta_s}\E|\widehat b-b|}{D/8}=\gamma .
\]
\end{proposition}
\begin{proof}
Lemma~\ref{lem:approx} gives $G_F(\eta)\ge c\sqrt E$ because $B(1)\ge\sqrt E-t\sqrt s$ and $\limsup t\sqrt{s/E}\le1/\sqrt r<1$. To prove \eqref{eq:secant}, take $v<1$ close enough to one that $v^2r>1$. For all large $T$, $B(z)>0$ on $[v,1]$. Define
\[
 y=S_t(z\eta),\qquad h=y/\norm y,\qquad a=z\eta-y .
\]
The clipped vector $a$ has at most $s$ nonzeros, all of magnitude at most $t$. On each nonzero coordinate of $y$ it has magnitude exactly $t$ and the sign of $y$. Hence $\norm a^2\le st^2$ and $h^\top a=t\norm h_1\ge t$, where $\norm h_1=\sum_i|h_i|$. The component perpendicular to $h$ has squared norm at most $(s-1)t^2$. The same bound holds for $z\eta$ since $y$ is parallel to $h$.

Differentiating $B(z)^2=\sum_i(|z\eta_i|-t)_+^2$ gives $B'(z)=h^\top\eta>0$, including at coordinate thresholds. Thus
\[
 B'(z)^2=E-\frac{\norm a^2-(h^\top a)^2}{z^2}
 \ge E-\frac{2(s-1)L}{v^2}.
\]
Integrating this bound for the positive derivative and using \eqref{eq:cube} at the two endpoints gives
\[
 \frac{\E F(\eta+Z)-\E F(v\eta+Z)}{(1-v)\sqrt E}
 \ge \sqrt{1-\frac{s-1}{s v^2 r_T^\star}}-o(1).
\]
The remainder is uniform for each fixed $v$. Choosing $v$ sufficiently close to one verifies \eqref{eq:secant} for any $u<\sqrt\gamma$. Apply Lemma~\ref{lem:local}. For the converse use Section~\ref{sec:lower} and the fact that the probability of a miss is bounded by the expected distance.
\end{proof}

This completes Theorem~\ref{thm:sharp} for unknown support and the strong-signal assertion of Theorem~\ref{thm:abs}. At $r\le1$ in Theorem~\ref{thm:sharp} the lower risk bound and nonnegativity suffice.
\paragraph{The boundary at fixed sparsity.}
For $s=s_0$ the two strict regimes in Proposition~\ref{prop:fixed} now follow from Section~\ref{sec:lower} and Proposition~\ref{prop:scan}. To see why $r=1$ is different, take $N=\lceil e^{T^2}\rceil$ and $D=2s_0Lr'/(wT)$. For each $j\ge2$ fix $r'=1+1/j$ and choose $T_j$ strictly increasing so the fraction is within $1/j$ of its proved limit. Along this sequence $r_T^\star\to1$ and the fraction tends to $1/s_0$. Repeating with $r'=1-1/j$ gives zero.

\subsection{Known direction and known support}\label{sec:known-sharp}
With the direction supplied, take $f(x)=\delta^\top x/\sqrt\Delta$. Then $\E f(z\eta+Z)=z\sqrt E$ exactly. With a containing set $S$ supplied, take $f(x)=\norm{x_S}$. By Jensen's inequality and the triangle inequality,
\[
 z\sqrt E\le \E f(z\eta+Z)\le z\sqrt E+\sqrt s,\qquad 0\le z\le1.
\]
If $TD/s\to\infty$, the remainder is $o(\sqrt E)$. In each case Lemma~\ref{lem:local} gives the full constant $\gamma=1$ under the stated conditions, uniformly also over the information supplied. The fixed-jump comparison in Section~\ref{sec:lower} gives the matching converse.

\subsection{Unknown noise level}\label{sec:unknown-noise}
Trimming gives us two blocks of observations in which the mean cannot change. We use the variation within these blocks to estimate the common noise variance. The scan still uses every observation.

Let $\ell=\lceil\lambda T\rceil$. Every admissible split lies between $\ell$ and $T-\ell$, inclusive. Thus the first $\ell$ observations all have mean $\mu$ and the last $\ell$ all have mean $\mu+\delta$. Write $\overline Y_{\rm f}$ and $\overline Y_{\rm l}$ for the respective block averages. For $\ell\ge2$ define
\begin{equation}\label{eq:edge}
 \widehat\sigma^2=\frac1{n_0}\left\{\sum_{t\le\ell}\norm{Y_t-\overline Y_{\rm f}}^2
 +\sum_{t>T-\ell}\norm{Y_t-\overline Y_{\rm l}}^2\right\},\qquad n_0=2N(\ell-1).
\end{equation}
Each contrast $U_k$ uses the two blocks only through their averages. Under Gaussian noise, the residuals within each block are independent of its average and of all observations outside the block. Consequently $\widehat\sigma$ is independent of the \emph{entire} vector of contrasts $(U_k)_{k\in\mathcal B_T}$. Each block contributes $\ell-1$ residual degrees of freedom per series, so $n_0\widehat\sigma^2/\sigma^2\sim\chi^2_{n_0}$ for every baseline and jump.

\begin{theorem}[Unknown noise level]\label{thm:unknown-noise}
Replace $\sigma$ by $\widehat\sigma$ in \eqref{eq:soft}. The resulting estimator attains every upper bound for unknown support in Theorems~\ref{thm:sharp}--\ref{thm:fine} and Proposition~\ref{prop:fixed}, under the same assumptions and uniformly in $\sigma>0$ for given $D$. The limits and orders in those results are therefore unchanged when $\sigma$ is unknown.
\end{theorem}

The proof compares the scores for known and estimated noise levels. The key is that the scan includes the unthresholded norm. This gives a bound on the effect of rescaling that holds for every input, regardless of which threshold maximizes the score.

\begin{proof}
\emph{Conditioning on the estimated scale.}
The lower bounds continue to hold because they already apply when $\sigma$ is known. For the upper bounds, put $\psi=\widehat\sigma/\sigma$. The new scan maximizes $F(U_k/\psi)$. Multiplying all scores by the same positive number $\psi$ preserves the selected date, including the tie rule. We can therefore apply the score
\[
 f_\psi(x)=\psi F(x/\psi)
\]
to the original contrasts. Conditional on $\psi$, these contrasts have their original joint law and $f_\psi$ is a fixed even, convex, 1-Lipschitz function. Since $n_0\asymp_\lambda NT$, the chi-square tail bounds give
\begin{equation}\label{eq:psi-tail}
 \Prb(|\psi-1|>\xi)\le 2\exp(-c_\lambda NT\xi^2),\qquad \xi>0 .
\end{equation}
Indeed, for the upper tail the chi-square Chernoff exponent is
$n_0\{(1+\xi)^2-1-2\log(1+\xi)\}/2\ge n_0\xi^2/2$.
The same argument with $-\xi$ gives the lower tail for $\xi<1$, and that tail is empty for $\xi\ge1$.

\emph{A uniform bound for the whole scan.}
The term $j=0$ in \eqref{eq:soft} gives $F(x)\ge\norm x-\sqrt N$. We also have $F(0)=0$. Together with convexity and the Lipschitz property, these facts imply
\begin{equation}\label{eq:benchmark}
 |f_\psi(x)-F(x)|\le\sqrt N\,|\psi-1|
 \qquad(x\in\R^N,\ \psi>0).
\end{equation}
To see this, take $0<a\le b$ and write $f_a(x)=aF(x/a)$. Convexity gives $f_b(x)\le f_a(x)$ since $x/b=(a/b)(x/a)$. In the other direction, Lipschitz continuity gives
\[
 f_a(x)-f_b(x)
 =a\{F(x/a)-F(x/b)\}-(b-a)F(x/b)
 \le (b-a)\{\norm x/b-F(x/b)\}
 \le (b-a)\sqrt N .
\]
Take $a=\min(1,\psi)$ and $b=\max(1,\psi)$ to obtain \eqref{eq:benchmark}.

For $|\psi-1|\le\xi$, taking expectations at the signal and at zero now yields
\begin{equation}\label{eq:psi-mean}
 \begin{aligned}
 \big|\E f_\psi(z\eta+Z)-\E F(z\eta+Z)\big|&\le\sqrt N\,\xi
       &&(0\le z\le1),\\
 |G_{f_\psi}(\eta)-G_F(\eta)|&\le2\sqrt N\,\xi .
 \end{aligned}
\end{equation}
We use the first inequality to preserve the local slope above the transition and the second to preserve the mean gap for weaker signals.

\emph{Above the transition.}
Suppose $r_T^\star\to r>1$, allowing $r=\infty$. Choose $\xi=\sqrt{D/N}$. Then $\sqrt N\,\xi=\sqrt D=o(\sqrt E)$ since $E\ge wTD$. Thus \eqref{eq:psi-mean} preserves the approximation in Lemma~\ref{lem:approx} uniformly over $|\psi-1|\le\xi$ and $0\le z\le1$. In particular, the gap remains at least a constant times $\sqrt E$. For each fixed $v<1$, the normalized secant in \eqref{eq:secant} changes by at most
\[
 \frac{2\sqrt D}{(1-v)\sqrt E}=o(1).
\]
The proof of Proposition~\ref{prop:scan} therefore applies conditionally with the same $\gamma$, for both growing and fixed sparsity. Since the distance is at most $T$, the contribution from $|\psi-1|>\xi$ is at most $2T e^{-c_\lambda TD}=o(e^{-MD})$ for every fixed $M>0$. Hence estimating the scale preserves the sharp exponent.

\emph{Weaker signals.}
Here we need only the gap bound from Appendix~\ref{app:sparse}. Suppose that for some $W>0$ common to the parameter class,
\begin{equation}\label{eq:main-gap}
 G_F(\eta)\ge\sqrt{TW}\quad\text{uniformly},\qquad TW\to\infty .
\end{equation}
Take $\xi=\sqrt{TW}/(4\sqrt N)$. On $|\psi-1|\le\xi$, \eqref{eq:psi-mean} gives $G_{f_\psi}(\eta)\ge\sqrt{TW}/2$. Applying Proposition~\ref{prop:tail} conditionally and using \eqref{eq:psi-tail} on the exceptional event gives
\[
 \E|\widehat b-b|
 \le \frac{C_\lambda}{e^{c_\lambda W}-1}
       +2T e^{-c_\lambda T^2 W}.
\]
For $W\le1$ the second term is $o(1/W)$ since $TW\to\infty$. For $W>1$ it is at most $e^{-c'_\lambda W}$ eventually. These are the same orders used in the known-scale proof. A miss costs at least one date, so this bound also controls the miss probability.

For clarity, the appendix uses \eqref{eq:main-gap} in two settings, with $\epsilon>0$ sufficiently small and fixed.
\begin{itemize}[leftmargin=*,itemsep=2pt,topsep=3pt]
\item For Theorems~\ref{thm:sub} and~\ref{thm:abs} below or at the transition, take $W=Dm^{-\beta(r)-\epsilon}$. In the recovery regime $W\to\infty$. In the failure regime of Appendix~\ref{app:absolute}, the gap is needed only when $T>Qm^{2\epsilon}$, where $Q=m^{\beta(r)}/D$. Then $TW>m^\epsilon$.
\item For Theorem~\ref{thm:fine}, take $W=e^{-\epsilon\kappa}/Q_0$. Appendix~\ref{app:fine} uses the gap only when $TW\ge e^{\epsilon\kappa}$.
\end{itemize}
In the remaining cases the trivial distance bound $T$ suffices, as in the appendix. All comparisons depend on the noise level only through the standardized signal, giving the asserted uniformity.
\end{proof}

The independence argument is specific to the end blocks. The first-difference estimate used for comparison in Section~\ref{sec:numerics} includes a difference across the break and depends on the contrasts. Theorem~\ref{thm:unknown-noise} does not cover that estimate.

\section{Why pooling loses the sharp exponent}\label{sec:information-gap}
Pooling maximizes $\norm{U_k}^2$ over $\mathcal B_T$. Rotating all observations by the same orthogonal matrix leaves this estimate unchanged. Such a rule cannot distinguish a jump concentrated in one series from a rotation spreading the same energy over all $N$ series. We quantify the cost of this invariance.

\begin{proposition}[Rotation-invariant dating]\label{prop:inv}
Let $R^*_{\rm inv}$ be the minimax miss probability on $\Theta_s$ among rotation-invariant rules. It is independent of $s$. With $I=D\wedge(TD^2/N)$, for all sufficiently large $T$,
\[
 \tfrac14 e^{-CI}\le R^*_{\rm inv}\le C_\lambda e^{-c_\lambda I}.
\]
Moreover, $R^*_{\rm inv}\to1$ if $T\to\infty$ and $I\to0$.
\end{proposition}
\begin{proof}
Rotating any jump onto the first axis preserves the noise law and leaves the baseline admissible. Thus each invariant rule has the same worst risk for $s=1$ and $s=N$. We may work with $s=N$.

\emph{Lower bound.} We construct laws $P_b$ with Kullback--Leibler divergence $\mathrm{KL}(P_b,P_{b+h})\le ChI$ for every admissible pair. If $TD/N>1$, a common baseline and fixed jump give divergence $hD/2$. Otherwise give each standardized jump coordinate an independent random sign and common magnitude $a=\sqrt{D/N}$. Use baseline $-\vartheta/2$ in noise units. Put $g(t)=\ind\{t>b\}-1/2$ and define $f$ similarly at $b+h$. Then $v=a^2\norm g^2=TD/(4N)\le1/4$ and $\rho=g^\top f/\norm g^2=1-2h/T$.

For one series the density relative to standard Gaussian noise is $\ell_g(y)=e^{-v/2}\cosh(ag^\top y)$. By additivity, the chi-square bound on divergence and $\ell_f\ge e^{-v/2}$,
\[
 \mathrm{KL}(P_b,P_{b+h})
 \le N e^{v/2}\E_0(\ell_g-\ell_f)^2
 =2Ne^{v/2}\{\cosh v-\cosh(v\rho)\}
 \le ChTD^2/N .
\]
The equality follows by averaging the Gaussian exponential moments over the signs. The last step integrates $\sinh t\le t\cosh v$ from $v|\rho|$ to $v$ and uses $1-\rho^2\le4h/T$.

For adjacent dates, Jensen's inequality gives $\aff^2\ge e^{-\mathrm{KL}}$, so the testing bound of Section~\ref{sec:lower} applies. If $I\to0$, Pinsker's inequality gives vanishing total variation over any fixed number of consecutive dates. The same multiple-date argument as in Section~\ref{sec:lower} gives the last claim.

\emph{Upper bound.} Pooling itself attains the bound. Apply Proposition~\ref{prop:tail} with $f(x)=\norm x$. Its variance under any standard Gaussian shift is at most one by the Gaussian Poincar\'e inequality. For $E\ge2$,
\[
 G_f(\eta)\ge\sqrt{N+E-1}-\sqrt N\ge c(\sqrt E\wedge E/\sqrt N).
\]
Thus $G_f(\eta)^2/T\ge c_\lambda I$. For $E<2$, $I\le D<2/(wT)$ and a larger prefactor suffices.
\end{proof}

For fixed $1<r<\infty$ in Theorem~\ref{thm:sharp}, $TD/N=2r_T^\star L/(wm)\to0$. Thus $I=o(D)$ and every invariant rule loses the entire leading exponent. If also $D=m^{\alpha+o(1)}$ with $0<\alpha<1$, then $I\to0$. Even the best invariant rule misses with worst-case probability tending to one, whereas the scan in \eqref{eq:soft} recovers the date uniformly.

\section{Finite-sample comparisons}\label{sec:numerics}
We compare exact recovery and mean absolute error (MAE) in two experiments. The first reuses panels on which we explored alternative scores. For the second we fixed \eqref{eq:soft} before generating fresh panels, increased the number of series beyond the number of dates and randomized the break location. The simulations examine behaviour at finite dimensions. They cannot establish a limiting minimax exponent.

\paragraph{Shared design.}
Use $\lambda=1/4$, $\sigma=1$, $\mu=0$, a uniform support of size $s$ and independent random signs. In units of $2L/(wT)$, the squared nonzero jumps have average $r_T^\star$. The equal design gives them all this value. The random design rescales $s$ independent squared standard normals to this average. For $r_T^\star=2,4$ the unequal design puts $0.9$ on each of $s-1$ coordinates and the rest on one coordinate.

\paragraph{Experiment A.}
For $N=96$, $T=256$, use $s=3,12,32$ and $b=64,80,128,192$. Half the panels therefore place the break at a trim limit. Use $r_T^\star=0.5,1,2,4$. The ten combinations of strength and jump design give $3\times4\times10=120$ cells with 100 independent panels each.

\paragraph{Experiment B.}
For $N=512$, $T=128$, use $s=4,16,64$ and draw $b$ uniformly from $32,\ldots,96$. Add $r_T^\star=0.25$ to the equal and random designs. The resulting $3\times12=36$ cells each have 120 independent panels.

\paragraph{Comparisons.}
All methods use the same panels and search the same trimmed dates. We use both the true noise scale and the difference-based estimate
\[
 \widehat\sigma_{\rm d}=\left\{\frac{\sum_{t=2}^T\norm{Y_t-Y_{t-1}}^2}{2N(T-1)}\right\}^{1/2}.
\]
This estimate is not covered by Theorem~\ref{thm:unknown-noise}. We report the scan with the estimate in \eqref{eq:edge} separately. For \citet{wang2018}, we use the $S_2$ projection direction from \texttt{InspectChangepoint} 1.2, fitted to all CUSUM columns with default threshold $\sqrt{\log(N\log T)/2}$. We maximize the absolute projected contrast over the trimmed dates.

Our reference mixture gives each date a score by summing over $a=0.5,1,\ldots,6$ and $p=2^{-j}$, $0\le j\le\lceil\log_2N\rceil$, the product over coordinates $y=U_{ki}$ of the factors
\[
 (1-1/N)\{1-p+p e^{-a^2/2}\cosh(ay)\}+\frac{e^{18y^2/37}}{N\sqrt{37}} .
\]
The last term allows for large jumps. We interpolate log factors on a mesh of spacing $1/32$ and take the highest scoring date. This empirical benchmark has no optimality guarantee here. In B we also report pooling and a benchmark that maximizes the absolute contrast along the true jump direction. These two dates are unchanged by common rescaling.

\begin{table}[htbp]
\caption{MAE in dates and percentage of dates recovered exactly. Experiment A uses 12,000 previously studied panels. Experiment B uses 4,320 fresh panels. The last row uses information unavailable to the other rules. The estimated scale is $\widehat\sigma_{\rm d}$.}\label{tab:results}
\centering\small
\begin{tabular}{@{}llrrrr@{}}
\toprule
& &\multicolumn{2}{c}{Known scale}&\multicolumn{2}{c}{Estimated scale}\\
\cmidrule(lr){3-4}\cmidrule(lr){5-6}
&Rule& MAE & Exact (\%)& MAE & Exact (\%)\\\midrule
A & Wang--Samworth &9.62&37.51&9.61&37.45\\
&Reference mixture &8.82&40.67&8.80&40.64\\
&Soft-threshold scan &9.49&39.31&9.50&39.27\\
\midrule
B & Wang--Samworth &4.21&52.82&4.20&52.82\\
&Reference mixture &4.11&56.50&4.12&56.46\\
&Soft-threshold scan &4.60&54.40&4.58&54.40\\
&Pooling &6.37&42.38&6.37&42.38\\
&Known direction &1.19&67.62&1.19&67.62\\
\bottomrule
\end{tabular}
\end{table}

\begin{table}[htbp]
\caption{Soft-threshold scan minus Wang--Samworth with estimated scale $\widehat\sigma_{\rm d}$. Positive gains in exact recovery and negative MAE differences favour the scan. Parentheses give paired Monte Carlo standard errors.}\label{tab:paired}
\centering\small
\begin{tabular}{@{}llrr@{}}
\toprule
Experiment & $s$ & Exact gain (percentage points) & MAE difference\\\midrule
A & 3 & $-0.68\ (0.48)$ & $+1.784\ (0.376)$\\
 & 12 & $+1.03\ (0.54)$ & $-0.400\ (0.270)$\\
 & 32 & $+5.10\ (0.60)$ & $-1.701\ (0.250)$\\
 & All & $+1.82\ (0.31)$ & $-0.106\ (0.175)$\\
\midrule
B & 4 & $+1.60\ (0.80)$ & $+1.094\ (0.247)$\\
 & 16 & $+1.39\ (0.79)$ & $+0.209\ (0.216)$\\
 & 64 & $+1.74\ (0.91)$ & $-0.188\ (0.139)$\\
 & All & $+1.57\ (0.48)$ & $+0.372\ (0.119)$\\
\bottomrule
\end{tabular}
\end{table}

\paragraph{Findings.}
Among rules without oracle information, the reference mixture had the best average performance on both losses in both experiments (Table~\ref{tab:results}). The scan recovered the exact date more often on average than Wang--Samworth in each experiment. The difference in MAE varied with sparsity. At the smallest $s$ in each experiment, the scan incurred larger errors on average (Table~\ref{tab:paired}). For $K$ equally weighted cells with $n$ draws each, we compute the standard error of a paired difference as $(\sum_c s_c^2/n)^{1/2}/K$, using the within-cell sample variances $s_c^2$.

Experiment B illustrates why the two losses can rank methods differently. With estimated scale, the scan gained 1.57 percentage points in exact recovery but lost 0.372 dates in MAE. Conditional on a miss, the average distance was 10.04 dates for the scan and 8.91 for Wang--Samworth. Errors of at least 20 dates contributed 2.87 and 2.34 dates, respectively, to the unconditional MAEs. The gains on small errors did not offset these larger misses.

How often does estimating the variance change the selected date? With the end-block estimate in \eqref{eq:edge}, the scan changes its choice in 54 panels in A and 39 in B. Its MAE is 9.53 with 39.28\% exact recovery in A, and 4.60 with 54.35\% in B.
\FloatBarrier
\section{Discussion}\label{sec:discussion}
Knowing the direction permits a single scalar search. Knowing only a set containing the changes can be just as effective when the signal per series is large enough. For a growing support bound, the loss quantified in Theorem~\ref{thm:sharp} comes from uncertainty about which coordinates to use. Below the transition, individually weak coordinates can still identify the date, even when the best rotation-invariant procedure fails.

\paragraph{Which features of the model matter?}
The sharp lower bound above the transition uses unequal jump sizes. A single visible coordinate carries the energy left over after the other coordinates have been placed just below the threshold. Equal-amplitude alternatives restrict this construction. The worst-case exponent therefore need not describe a particular simulation design. The strict inequalities in Theorems~\ref{thm:sub} and~\ref{thm:fine} also leave critical windows unresolved.

\paragraph{Noise calibration.}
Theorem~\ref{thm:unknown-noise} covers an unknown variance common to all series. If the variances differ, each series needs its own scale, estimated from about $2\lambda T$ observations. The errors then do not average over the panel, and the benchmarks $b_j$ would need a separate analysis. Non-Gaussian tails can change the appropriate high thresholds. Dependence between series or over time can also change the increment bound in Lemma~\ref{lem:increment}.

\paragraph{Open questions.}
Can one reduce the frequency of large finite-sample errors while retaining the sharp exponent? The reference mixture suggests studying alternative scores. A useful criterion would combine the local slope in Lemma~\ref{lem:local} with control of fluctuations far from the true date. A second question is the exact boundary behaviour when $\alpha_T$ approaches $\beta(r)$ or $z_T$ approaches one. Finally, for several breaks a contrast may combine changes in different directions. Our one-break argument uses the fact that all contrast means lie on the same ray.

\paragraph{Code availability.}
The R code and simulated results for both experiments are available at
{\small\url{https://github.com/MarcoNZreal/common-mean-breaks-replication}}. Use the \href{https://github.com/MarcoNZreal/common-mean-breaks-replication/tree/ccd4f9332fca55bb3d4d8235663e7a15de348c1b/single-scan}{\texttt{single-scan} directory} (commit \texttt{ccd4f9332}). The file \texttt{soft\_scan.R} implements \eqref{eq:soft}. Running \texttt{Rscript tables.R} in that directory reproduces Tables~\ref{tab:results} and~\ref{tab:paired} from the stored estimates. The script \texttt{edge\_scale.R} in the same directory repeats the scan with the noise estimate in \eqref{eq:edge}. Panel $i$ uses seed $6271000+i$ in A and $23081000+i$ in B.

\appendix
\section{Bounds for weak changes}\label{app:sparse}
\subsection{The soft-threshold score below the transition}\label{app:soft}
The threshold must balance the signal retained from the changing series against the contribution of inactive series. We show that one threshold in the scan achieves this balance uniformly over all admissible dates. In the lemma $G_F$ denotes the mean score increase defined in Section~\ref{sec:construction}.

A high threshold suppresses most null coordinates but also discards much of each weak jump. With the notation below, the additional squared norm has order at least $E m^{-q}$ on the power scale. If it dominates the null contribution, taking a square root costs the exponent $q$ in the squared score gap. If noise dominates, the increase in the norm is instead proportional to the increase in its square divided by the null norm. This gives the competing exponent $1-\tau+2q$. The threshold minimizes the larger cost.

\begin{lemma}[Mean gap at a useful threshold]\label{lem:gap}
Fix $0<r\le1$, $0<c_0<C_0<\infty$ and a deterministic sequence $\zeta_T\ge0$ tending to zero. Suppose $\liminf\log(TD)/L>\beta(r)$. For each sufficiently small fixed $\epsilon>0$, the bound
\begin{equation}\label{eq:g}
 G_F(\eta)^2\ge TD\,m^{-\beta(r)-\epsilon}
\end{equation}
holds for all sufficiently large $T$ simultaneously for every $\eta$ with $\norm{\eta}_0\le s$ and
\[
 c_0TD\le E=\norm{\eta}^2\le C_0TD,\qquad
 2(r-\zeta_T)sL\le E\le C_0sL .
\]
The threshold used to prove the bound is common to all these vectors. The scan need not know which threshold works.
\end{lemma}
\begin{proof}
Choose a fixed $0<a<r$ sufficiently close to $r$. Put
\[
 \tau=
 \begin{cases}
 4a,&a\le1/3,\\
 (1+a)^2/(4a),&a>1/3,
 \end{cases}
 \qquad q=(\sqrt\tau-\sqrt a)^2.
\]
This choice has the same algebraic form as the ideal classification threshold of \citet[preprint, Theorem~3, equation (3.3)]{dj}. With sparsity exponent $p$ and signal parameter $pa$, their threshold exponent is $p\tau$ in the corresponding regions. Here we establish the required mean gap directly, uniformly over the vectors in the lemma.

In both cases $a<\tau\le4/3$ and
\begin{equation}\label{eq:opt}
 \max\{q,1-\tau+2q\}=\beta(a).
\end{equation}
Indeed, for $a\le1/3$ we have $q=a$, and for $a>1/3$ we have $q=\tau-1$. Choose $a$ so $\beta(a)<\beta(r)+\epsilon/2<\liminf\log(TD)/L$.

Use the nearest integer $j$ to $\sqrt{2\tau L}$, which belongs to the scan for large $T$. Write $g_j(x)=\E(|G_0+x|-j)_+^2$. It is convex and even. We have $g_j(0)\le m^{-\tau+o(1)}$ by the Gaussian tail moment. For $x\ge\sqrt{2aL}$,
\begin{equation}\label{eq:one}
 g_j(x)-g_j(0)\ge x^2 m^{-q-o(1)}.
\end{equation}
For $x\le2j+2$, restrict $G_0$ to $[(j-x)_++1,(j-x)_++2]$. The squared excess is at least one, and the interval has probability at least $m^{-q-o(1)}$ by the normal density. Subtracting $g_j(0)$ and dividing by $x^2=O(L)$ leaves the displayed order since $\tau>q$. For $x>2j+2$, $G_0\ge0$ alone gives $g_j(x)\ge x^2/8$.

Coordinates of magnitude less than $\sqrt{2aL}$ carry at most $2asL$ energy. The remaining fraction is at least $1-a/(r-\zeta_T)\ge(r-a)/(2r)$ eventually, independently of $\eta$. Thus for $B=b_j^2$ and $A=\E H_j(\eta+Z)^2-B$,
\[
 A\ge E\,m^{-q-o(1)},\qquad B\le E\,m^{1-\tau+o(1)}.
\]
The variance of $H_j(\eta+Z)$ is at most one by the Gaussian Poincar\'e inequality. Here $A\to\infty$ by $\liminf\log(TD)/L>\beta(a)\ge q$. Therefore
\[
 \E H_j(\eta+Z)-b_j
 \ge \sqrt{B+A-1}-\sqrt B
 \ge c\min\{\sqrt A,A/\sqrt B\}
 \ge \sqrt E\,m^{-\beta(a)/2-o(1)}.
\]
The last step uses \eqref{eq:opt}. This lower bound dominates $p_j+C=O(\log(2+L))$ by a positive power of $m$. Subtracting the scan penalty and the null expectation proves \eqref{eq:g}.
\end{proof}

\paragraph{Application to the full scan.}
For $0<r\le1$, $wTD\le E=v_bD\le TD/4$ and $E/(2sL)\ge r_T^\star$. Thus we can take $c_0=w/2$, $C_0=2/w$ and $\zeta_T=|r_T^\star-r|$ in Lemma~\ref{lem:gap}. We use the lemma whenever $\liminf\log(TD)/L>\beta(r)$.

At $r=0$ with $\log(TD/s)=o(L)$ and $\liminf\log(TD)/L>1$, use $j=0$. Then $E/N=m^{-1+o(1)}$ and
\[
 \E\norm{\eta+Z}-\sqrt N\ge\sqrt{N+E-1}-\sqrt N
 \ge c E/\sqrt N.
\]
Since $E^2/N=TD\,m^{-1+o(1)}$ grows at least as a positive power of $m$, the bounded null mean in \eqref{eq:noise} is negligible. This proves \eqref{eq:g} also at $r=0$ under these hypotheses.

\begin{proof}[Proof of Theorem~\ref{thm:sub}, part 2]
Here $\liminf\alpha_T>\beta(r)$, so \eqref{eq:g} gives $G_F(\eta)^2/T\ge W=Dm^{-\beta(r)-\epsilon}\to\infty$ for each sufficiently small fixed $\epsilon>0$. Proposition~\ref{prop:tail} bounds both risks of \eqref{eq:soft} by $C_\lambda e^{-c_\lambda W}$. Combine this with \eqref{eq:binary} for $r<1$ or the known-direction lower bound at $r=1$, then let $\epsilon\downarrow0$. This proves \eqref{eq:exp} for both losses.
\end{proof}

\subsection{Expected distance}\label{app:absolute}
\begin{proof}[Proof of Theorem~\ref{thm:abs}]
Write $Q=m^{\beta(r)}/D$. In the failure regime $Q$ grows at least as a positive power of $m$. For the lower bound, take any sufficiently small fixed $\epsilon>0$ and let $h=\lfloor (T\wedge Q)m^{-\epsilon}\rfloor$. If $h\ge1$, repeat Section~\ref{sec:lower} with only dates $b_0$ and $b_0+h$, $q=s$ blocks and $d^2=D/s$. Now $h/T\le m^{-\epsilon}$, so $B=wT+O(h+1)$ and $hd^2=O(Lm^{-\epsilon})=o(1)$. Lemma~\ref{lem:post} still applies with $a=r$. Retaining the explicit $h$ in the first bound of \eqref{eq:hid} gives
\[
 -\log\aff_{\rm hid}\le 4hD e^{hd^2}m^{-\beta(r)+o(1)}
 \le m^{-\epsilon+o(1)}.
\]
Thus the overlap is $1-o(1)$. Integrating the sum of the two absolute losses against the common minimum density gives $\mathcal A^*\ge h(1-o(1))/2$. If $h=0$, the identical comparison at distance one gives a positive constant, since $Q\to\infty$ polynomially in $m$ and $D/s=O(L/T)=o(L)$. This proves the lower bound up to $m^{-\epsilon}$ and an absolute factor.

For the upper bound use $T$ if $T\le Qm^{2\epsilon}$. Restrict to the subsequence $T>Qm^{2\epsilon}$ if it is infinite. On this subsequence $\liminf\log(TD)/L\ge\beta(r)+2\epsilon$. Appendix~\ref{app:soft}, including its $r=0$ case, gives $G_F(\eta)^2/T\ge m^{-\epsilon}/Q$. By Proposition~\ref{prop:tail} the expected loss is at most $C_\lambda Qm^\epsilon$. The two cases give $C_\lambda(T\wedge Q)m^{2\epsilon}$. Let $\epsilon\downarrow0$.

The recovery assertions follow from Proposition~\ref{prop:scan} and Appendix~\ref{app:soft}, using $\mathcal A^*\ge R^*$.
\end{proof}

\subsection{Slowly growing signal per affected series}\label{app:fine}

\begin{proof}[Proof of Theorem~\ref{thm:fine}]
Use the fully hidden construction with $h=o(T)$. Then $\nu^2=BD/s=(1+o(1))\kappa$ and $hd^2=h\kappa/(wT)=o(\kappa)$. Here we need the finite bound in Lemma~\ref{lem:post}. Taking $u=1$ gives $C_M\le6e^{\nu^2}/M$. Substituting in the first inequality of \eqref{eq:hid} yields
\[
 -\log\aff_{\rm hid}\le (hD/m)\exp\{\kappa+o(\kappa)\}.
\]
Taking $h=1$ gives the converse for the exponent in the recovery regime. On the failure side, fixed $h$ gives $R^*\to1$ by the multi-date argument. For expected loss fix a small $\epsilon>0$ and set $h=1\vee\lfloor(T\wedge Q_0)e^{-\epsilon\kappa}\rfloor$. Then $h=o(T)$ and $h/Q_0\le Q_0^{-1}+e^{-\epsilon\kappa}$ decays exponentially in $\kappa$ because $\liminf z_T>1$. The two-date overlap tends to one, so $\mathcal A^*\ge h(1-o(1))/2$ as in Appendix~\ref{app:absolute}.

For the upper bounds let $W=e^{-\epsilon\kappa}/Q_0$, with $\epsilon>0$ arbitrarily small. It suffices to work when $TW\ge e^{\epsilon\kappa}$. In the recovery regime $W\ge e^{\epsilon\kappa}$ eventually for small enough $\epsilon$. In the failure regime the complementary case $T<Q_0e^{2\epsilon\kappa}$ is covered by the trivial loss bound $T$.

At the true date, $E=v_bD\asymp TD$ and $E\ge s\kappa$. Fix $a=1-\epsilon/2$ and take the nearest integer $j$ to $2\sqrt{a\kappa}$, within the scan since $\kappa=o(L)$. Coordinates with $|\eta_i|\ge\sqrt{a\kappa}$ carry at least $(1-a)E$ energy. The interval argument in \eqref{eq:one} gives
\[
 g_j(x)-g_j(0)\ge x^2 e^{-a\kappa/2-o(\kappa)}
 \quad (|x|\ge\sqrt{a\kappa}),\qquad
 g_j(0)\le e^{-2a\kappa+o(\kappa)}.
\]
Here the rounding and normal tail factors contribute only $o(\kappa)$ in the log. With $A,B$ as in Lemma~\ref{lem:gap},
\[
 A\ge E e^{-a\kappa/2-o(\kappa)},\qquad B\le N e^{-2a\kappa+o(\kappa)},\qquad
 \min(A,A^2/B)\ge (TD/m)e^{a\kappa-o(\kappa)} .
\]
Indeed $E/N\asymp\kappa/m$ and $\kappa=o(L)$. Thus the first term $A$ exceeds the claimed order, and $A^2/B$ supplies the stated exponent. This lower bound exceeds $TW$ by a factor $e^{\epsilon\kappa/2-o(\kappa)}$. Since $TW\ge e^{\epsilon\kappa}$, the variance bound and subtraction of $p_j+O(1)$ as in Lemma~\ref{lem:gap} give $G_F(\eta)^2\ge TW$.

By Proposition~\ref{prop:tail}, in the recovery regime $R^*\le\mathcal A^*\le Ce^{-cW}$. In the failure regime the bound $C/W$ together with the trivial case gives $\mathcal A^*\le C(T\wedge Q_0)e^{2\epsilon\kappa}$. Letting $\epsilon\downarrow0$ proves the assertions.
\end{proof}

\FloatBarrier

\section*{Statement on AI use}
\addcontentsline{toc}{section}{Statement on AI use}
\begingroup\interlinepenalty=10000\relax

During the preparation of this manuscript, the authors used ChatGPT (Astra 6.2, Astra 6.3 and Sol 6) and Claude (Sonnet 5.5, Opus 5.5 and Opus 5.6) to explore research ideas, suggest mathematical constructions and proof strategies, develop and check mathematical arguments, assist with drafting and revising the exposition, improve clarity and grammar, and assist in designing, implementing and checking the simulation experiments. The authors thank OpenAI for providing complimentary access to ChatGPT through the ChatGPT for Academic Researchers program.

The authors have critically reviewed the AI-assisted material, verified the mathematical arguments and proofs, checked the simulation code and numerical results, and reviewed the final manuscript. They take full responsibility for the accuracy, originality and intellectual integrity of the work.

\par\endgroup
\clearpage
\renewcommand{\bibsection}{\section*{References}\addcontentsline{toc}{section}{References}}


\begin{thebibliography}{32}
\providecommand{\natexlab}[1]{#1}

\bibitem[Bai(1997)]{bai1997}
Jushan Bai.
\newblock Estimating multiple breaks one at a time.
\newblock \emph{Econometric Theory}, 13\penalty0 (3):\penalty0 315--352, 1997.
\newblock \href{https://doi.org/10.1017/S0266466600005831}{doi: 10.1017/S0266466600005831}.

\bibitem[Bai(2010)]{bai2010}
Jushan Bai.
\newblock Common breaks in means and variances for panel data.
\newblock \emph{J. Econometrics}, 157\penalty0 (1):\penalty0 78--92, 2010.
\newblock \href{https://doi.org/10.1016/j.jeconom.2009.10.020}{doi: 10.1016/j.jeconom.2009.10.020}.

\bibitem[Bai et~al.(1998)Bai, Lumsdaine, and Stock]{bai1998}
Jushan Bai, Robin~L. Lumsdaine, and James~H. Stock.
\newblock Testing for and dating common breaks in multivariate time series.
\newblock \emph{Rev. Econom. Stud.}, 65\penalty0 (3):\penalty0 395--432, 1998.
\newblock \href{https://doi.org/10.1111/1467-937X.00051}{doi: 10.1111/1467-937X.00051}.

\bibitem[Baltagi et~al.(2017)Baltagi, Kao, and Liu]{baltagi2017}
Badi~H. Baltagi, Chihwa Kao, and Long Liu.
\newblock Estimation and identification of change points in panel models with
  nonstationary or stationary regressors and error term.
\newblock \emph{Econometric Rev.}, 36\penalty0 (1--3):\penalty0 85--102, 2017.
\newblock \href{https://doi.org/10.1080/07474938.2015.1114262}{doi: 10.1080/07474938.2015.1114262}.

\bibitem[Bhattacharjee et~al.(2017)Bhattacharjee, Banerjee, and
  Michailidis]{bhattacharjee2017}
Monika Bhattacharjee, Moulinath Banerjee, and George Michailidis.
\newblock Common change point estimation in panel data from the least squares
  and maximum likelihood viewpoints.
\newblock \href{https://arxiv.org/abs/1708.05836}{arXiv:1708.05836}, 2017.

\bibitem[Boucheron et~al.(2013)Boucheron, Lugosi, and Massart]{blm2013}
St\'ephane Boucheron, G\'abor Lugosi, and Pascal Massart.
\newblock \emph{Concentration Inequalities: A Nonasymptotic Theory of Independence}.
\newblock Oxford University Press, Oxford, 2013.
\newblock \href{https://doi.org/10.1093/acprof:oso/9780199535255.001.0001}{doi: 10.1093/acprof:oso/9780199535255.001.0001}.

\bibitem[Donoho and Jin(2009)]{dj}
David Donoho and Jiashun Jin.
\newblock Feature selection by higher criticism thresholding achieves the optimal phase diagram.
\newblock \emph{Philos. Trans. R. Soc. A}, 367(1906):4449--4470, 2009.
\newblock \href{https://doi.org/10.1098/rsta.2009.0129}{doi: 10.1098/rsta.2009.0129}.
\newblock Preprint cited in Appendix~\ref{app:soft} as \emph{Feature selection by higher criticism thresholding: optimal phase diagram}, \href{https://arxiv.org/abs/0812.2263}{arXiv:0812.2263}.

\bibitem[Enikeeva and Harchaoui(2019)]{enikeeva2019}
Farida Enikeeva and Zaid Harchaoui.
\newblock High-dimensional change-point detection under sparse alternatives.
\newblock \emph{Ann. Statist.}, 47(4):2051--2079, 2019.
\newblock \href{https://doi.org/10.1214/18-AOS1740}{doi: 10.1214/18-AOS1740}.

\bibitem[Fan et~al.(2013)Fan, Jin, and Yao]{fjy2013}
Yingying Fan, Jiashun Jin, and Zhigang Yao.
\newblock Optimal classification in sparse {Gaussian} graphic model.
\newblock \emph{Ann. Statist.}, 41(5):2537--2571, 2013.
\newblock \href{https://doi.org/10.1214/13-AOS1163}{doi: 10.1214/13-AOS1163}.

\bibitem[Fan and Mackey(2017)]{fm2017}
Zhou Fan and Lester Mackey.
\newblock Empirical Bayesian analysis of simultaneous changepoints in multiple data sequences.
\newblock \emph{Ann. Appl. Stat.}, 11(4):2200--2221, 2017.
\newblock \href{https://doi.org/10.1214/17-AOAS1075}{doi: 10.1214/17-AOAS1075}.

\bibitem[Fischer and Picard(2020)]{fischer2020}
Aur{\'e}lie Fischer and Dominique Picard.
\newblock On change-point estimation under {S}obolev sparsity.
\newblock \emph{Electron. J. Stat.}, 14\penalty0 (1):\penalty0 1648--1689,
  2020.
\newblock \href{https://doi.org/10.1214/20-EJS1692}{doi: 10.1214/20-EJS1692}.

\bibitem[Fotopoulos et~al.(2010)Fotopoulos, Jandhyala, and Khapalova]{fjk2010}
Stergios~B. Fotopoulos, Venkata~K. Jandhyala, and Elena Khapalova.
\newblock Exact asymptotic distribution of change-point {MLE} for change in the mean of {Gaussian} sequences.
\newblock \emph{Ann. Appl. Stat.}, 4(2):1081--1104, 2010.
\newblock \href{https://doi.org/10.1214/09-AOAS294}{doi: 10.1214/09-AOAS294}.

\bibitem[Fryzlewicz(2014)]{fryzlewicz2014}
Piotr Fryzlewicz.
\newblock Wild binary segmentation for multiple change-point detection.
\newblock \emph{Ann. Statist.}, 42\penalty0 (6):\penalty0 2243--2281, 2014.
\newblock \href{https://doi.org/10.1214/14-AOS1245}{doi: 10.1214/14-AOS1245}.

\bibitem[Horv{\'a}th and Hu{\v{s}}kov{\'a}(2012)]{horvath2012}
Lajos Horv{\'a}th and Marie Hu{\v{s}}kov{\'a}.
\newblock Change-point detection in panel data.
\newblock \emph{J. Time Series Anal.}, 33\penalty0 (4):\penalty0 631--648,
  2012.
\newblock \href{https://doi.org/10.1111/j.1467-9892.2012.00796.x}{doi: 10.1111/j.1467-9892.2012.00796.x}.

\bibitem[Ingster et~al.(2009)Ingster, Pouet, and Tsybakov]{ipt}
Yuri~I. Ingster, Christophe Pouet, and Alexandre~B. Tsybakov.
\newblock Classification of sparse high-dimensional vectors.
\newblock \emph{Philos. Trans. R. Soc. A}, 367(1906):4427--4448, 2009.
\newblock \href{https://doi.org/10.1098/rsta.2009.0156}{doi: 10.1098/rsta.2009.0156}.
\newblock Preprint cited in Section~\ref{sec:classification} as \emph{Sparse classification boundaries}, \href{https://arxiv.org/pdf/0903.4807\#page=4}{arXiv:0903.4807}, Section~1.2, p.~4.

\bibitem[Kaul and Michailidis(2025)]{kaul2025}
Abhishek Kaul and George Michailidis.
\newblock Inference for change points in high dimensional mean shift models.
\newblock \emph{Statist. Sinica}, 35(2):\penalty0 1205--1229, 2025.
\newblock \href{https://doi.org/10.5705/ss.202022.0323}{doi: 10.5705/ss.202022.0323}.

\bibitem[Kaul et~al.(2021)Kaul, Fotopoulos, Jandhyala, and Safikhani]{kaul2021}
Abhishek Kaul, Stergios~B. Fotopoulos, Venkata~K. Jandhyala, and Abolfazl
  Safikhani.
\newblock Inference on the change point under a high dimensional sparse mean
  shift.
\newblock \emph{Electron. J. Stat.}, 15\penalty0 (1):\penalty0 71--134, 2021.
\newblock \href{https://doi.org/10.1214/20-EJS1791}{doi: 10.1214/20-EJS1791}.

\bibitem[Korostelev and Lepski(2008)]{korostelev2008}
Alexander Korostelev and Oleg Lepski.
\newblock On a multi-channel change-point problem.
\newblock \emph{Math. Methods Statist.}, 17\penalty0 (3):\penalty0 187--197,
  2008.
\newblock \href{https://doi.org/10.3103/S1066530708030010}{doi: 10.3103/S1066530708030010}.

\bibitem[Liu and Liu(2026)]{liu2026}
Bin Liu and Yufeng Liu.
\newblock A general {U}-statistic framework for high-dimensional multiple
  change-point analysis.
\newblock \href{https://arxiv.org/abs/2607.11256}{arXiv:2607.11256}, 2026.

\bibitem[Liu et~al.(2021)Liu, Gao, and Samworth]{liu2021}
Haoyang Liu, Chao Gao, and Richard~J. Samworth.
\newblock Minimax rates in sparse, high-dimensional change point detection.
\newblock \emph{Ann. Statist.}, 49\penalty0 (2):\penalty0 1081--1112, 2021.
\newblock \href{https://doi.org/10.1214/20-AOS1994}{doi: 10.1214/20-AOS1994}.

\bibitem[Moen et~al.(2024)Moen, Glad, and Tveten]{moen2024}
Per August~Jarval Moen, Ingrid~Kristine Glad, and Martin Tveten.
\newblock Efficient sparsity adaptive changepoint estimation.
\newblock \emph{Electron. J. Stat.}, 18\penalty0 (2):\penalty0 3975--4038,
  2024.
\newblock \href{https://doi.org/10.1214/24-EJS2294}{doi: 10.1214/24-EJS2294}.

\bibitem[Pilliat et~al.(2023)Pilliat, Carpentier, and Verzelen]{pilliat2023}
Emmanuel Pilliat, Alexandra Carpentier, and Nicolas Verzelen.
\newblock Optimal multiple change-point detection for high-dimensional data.
\newblock \emph{Electron. J. Stat.}, 17\penalty0 (1):\penalty0 1240--1315,
  2023.
\newblock \href{https://doi.org/10.1214/23-EJS2126}{doi: 10.1214/23-EJS2126}.

\bibitem[Rea et~al.(2010)Rea, Reale, Cappelli, and Brown]{rea2010}
William Rea, Marco Reale, Carmela Cappelli, and Jennifer Brown.
\newblock Identification of changes in mean with regression trees: An
  application to market research.
\newblock \emph{Econometric Rev.}, 29\penalty0 (5--6):\penalty0 754--777, 2010.
\newblock \href{https://doi.org/10.1080/07474938.2010.482001}{doi: 10.1080/07474938.2010.482001}.

\bibitem[Sen and Srivastava(1975)]{sen1975}
Ashish Sen and Muni~S. Srivastava.
\newblock On tests for detecting change in mean.
\newblock \emph{Ann. Statist.}, 3\penalty0 (1):\penalty0 98--108, 1975.
\newblock \href{https://doi.org/10.1214/aos/1176343001}{doi: 10.1214/aos/1176343001}.

\bibitem[Siegmund et~al.(2011)Siegmund, Yakir, and Zhang]{syz2011}
David Siegmund, Benjamin Yakir, and Nancy~R. Zhang.
\newblock Detecting simultaneous variant intervals in aligned sequences.
\newblock \emph{Ann. Appl. Stat.}, 5(2A):645--668, 2011.
\newblock \href{https://doi.org/10.1214/10-AOAS400}{doi: 10.1214/10-AOAS400}.

\bibitem[Verzelen et~al.(2023)Verzelen, Fromont, Lerasle, and
  Reynaud-Bouret]{verzelen2023}
Nicolas Verzelen, Magalie Fromont, Matthieu Lerasle, and Patricia
  Reynaud-Bouret.
\newblock Optimal change-point detection and localization.
\newblock \emph{Ann. Statist.}, 51\penalty0 (4):\penalty0 1586--1610, 2023.
\newblock \href{https://doi.org/10.1214/23-AOS2297}{doi: 10.1214/23-AOS2297}.

\bibitem[Vostrikova(1981)]{vostrikova1981}
L.~Yu. Vostrikova.
\newblock Detecting ``disorder'' in multidimensional random processes.
\newblock \emph{Soviet Math. Dokl.}, 24:\penalty0 55--59, 1981.

\bibitem[Wang and Shao(2023)]{wangshao2023}
Runmin Wang and Xiaofeng Shao.
\newblock Dating the break in high-dimensional data.
\newblock \emph{Bernoulli}, 29\penalty0 (4):\penalty0 2879--2901, 2023.
\newblock \href{https://doi.org/10.3150/22-BEJ1567}{doi: 10.3150/22-BEJ1567}.

\bibitem[Wang and Samworth(2018)]{wang2018}
Tengyao Wang and Richard~J. Samworth.
\newblock High dimensional change point estimation via sparse projection.
\newblock \emph{J. R. Stat. Soc. Ser. B Stat. Methodol.}, 80\penalty0
  (1):\penalty0 57--83, 2018.
\newblock \href{https://doi.org/10.1111/rssb.12243}{doi: 10.1111/rssb.12243}.

\bibitem[Xiang and Gao(2026)]{xianggao2026}
Daniel Xiang and Chao Gao.
\newblock Sharp phase transitions in high-dimensional changepoint detection.
\newblock \emph{Bernoulli}, 32(1):777--797, 2026.
\newblock \href{https://doi.org/10.3150/25-BEJ1879}{doi: 10.3150/25-BEJ1879}.

\bibitem[Zhang and Chen(2026)]{zhang2026}
Guoqing Zhang and Zhaixin Chen.
\newblock High-dimensional nonparametric change-point detection via low-rank
  degree-three density projection.
\newblock \href{https://arxiv.org/abs/2608.15466}{arXiv:2608.15466}, 2026.

\bibitem[Zhang et~al.(2010)Zhang, Siegmund, Ji, and Li]{zhang2010}
Nancy~R. Zhang, David~O. Siegmund, Hanlee Ji, and Jun~Z. Li.
\newblock Detecting simultaneous changepoints in multiple sequences.
\newblock \emph{Biometrika}, 97\penalty0 (3):\penalty0 631--645, 2010.
\newblock \href{https://doi.org/10.1093/biomet/asq025}{doi: 10.1093/biomet/asq025}.

\end{thebibliography}
\end{document}